\documentclass[11pt,reqno]{amsart}
\usepackage[T1]{fontenc}
\usepackage{lmodern}
\usepackage{amsmath,amssymb,amsthm,mathtools,mathrsfs}
\usepackage[a4paper,textwidth=158mm,textheight=241mm,centering,headheight=14pt]{geometry}
\usepackage[expansion=false]{microtype}
\usepackage{xcolor}
\definecolor{ink}{RGB}{23,52,92}
\usepackage[colorlinks=true,linkcolor=ink,citecolor=ink,urlcolor=ink,
 pdftitle={A logarithmic secondary term in the first moment of quartic Dirichlet L-functions},
 pdfauthor={Ziwei Hong},bookmarksnumbered=true]{hyperref}
\newtheorem{theorem}{Theorem}[section]
\newtheorem{proposition}[theorem]{Proposition}
\newtheorem{lemma}[theorem]{Lemma}
\newtheorem{corollary}[theorem]{Corollary}
\numberwithin{equation}{section}
\newcommand{\Z}{\mathbb Z}
\newcommand{\C}{\mathbb C}
\newcommand{\Q}{\mathbb Q}

\newcommand{\OO}{\mathcal O}
\newcommand{\eps}{\varepsilon}
\newcommand{\bchi}{\overline{\chi}}
\newcommand{\Ind}{\mathbf 1}
\newcommand{\F}{\mathcal F}
\newcommand{\X}{\mathcal X}
\newcommand{\D}{\mathcal D}
\newcommand{\zk}{\zeta_K^{(2)}}
\newcommand{\zo}{\zeta^{(2)}}
\newcommand{\ga}{\Gamma_{\C}^{*}}
\newcommand{\dd}{\,\mathrm d}
\newcommand{\qs}[2]{\left(\frac{#1}{#2}\right)_{\!4}}
\newcommand{\N}{\mathrm N}
\newcommand{\uh}{u_*}
\newcommand{\avw}{\mathfrak a}
\newcommand{\Co}{C_{\mathrm o}}
\newcommand{\rline}{\mathcal R}
\newcommand{\mm}{\mathcal M}
\DeclareMathOperator*{\Res}{Res}
\DeclareMathOperator*{\Fp}{FP}
\DeclareMathOperator{\rad}{rad}
\DeclareMathOperator{\ord}{ord}
\DeclareMathOperator{\Tr}{Tr}
\renewcommand{\Re}{\operatorname{Re}}
\renewcommand{\Im}{\operatorname{Im}}
\allowdisplaybreaks[2]
\title[The first moment of quartic Dirichlet $L$-functions]
{A logarithmic secondary term in the first moment of quartic Dirichlet $L$-functions}
\author{Ziwei Hong}
\address{School of Mathematical Sciences, Renmin University of China, Beijing 100872, China}
\address{School of Mathematics and Statistics, UNSW Sydney, Sydney NSW 2033, Australia}
\email{hongziwei@live.com}
\date{}
\begin{document}
\begin{abstract}
Assuming the generalized Riemann hypothesis for Dirichlet
$L$-functions and finite order Hecke $L$-functions over $\Q(i)$,
we evaluate the smoothed first moment of $L\bigl(\frac{1}{2},\chi\bigr)$ over
primitive quartic Dirichlet characters $\chi$ of odd conductor
$q$ with $\chi^2$ primitive modulo $q$. In addition to the main
term of order $Q$, we obtain a secondary term
$Q^{\frac{3}{4}}P_\Phi(\log Q)$ with error $O_{\Phi,\eps}(Q^{\frac{7}{10}+\eps})$.
For nonzero nonnegative $\Phi$, the polynomial $P_\Phi$ is
linear with negative leading coefficient. Only even characters
contribute to the logarithm. We also evaluate a weighted
first moment of quartic metaplectic theta coefficients over
the positive integers, with terms of orders $X^{\frac{3}{4}}$ and
$X^{\frac{1}{2}}$ and error $O_{V,\eps}(X^{\frac{1}{4}+\eps})$. The coefficient
of $X^{\frac{1}{2}}$ determines the logarithmic term in the Dirichlet
moment.
\end{abstract}
\maketitle

\section{Introduction}\label{sec:intro}

The pole at $\frac{5}{4}$ of the quartic Gauss sum series suggests a
secondary term of order $Q^{\frac{3}{4}}$ in the first moment of
quartic Dirichlet $L$-functions of conductor about $Q$.
We show that a second polar line passes through the same
point when the $L$-functions are evaluated at $\frac{1}{2}$.
For even characters this gives a double pole and hence a
term of order $Q^{\frac{3}{4}}\log Q$.

\subsection{Main results}
For odd $q>1$, let $\X(q)$ denote the set of primitive quartic
characters $\chi$ modulo $q$ such that $\chi^2$ is also primitive
modulo $q$. Each local component of $\chi$ has order four.
Thus $\X(q)$ is empty unless $q$ is squarefree and all its
prime divisors are $1\bmod4$, in which case there are two
choices at each prime. For $j=0,1$, write $\X_j(q)$ for the
characters in $\X(q)$ with $\chi(-1)=(-1)^j$.
For $\Phi\in C_c^\infty(0,\infty)$, set
\[
 \mm_j(Q;\Phi)=
 \sum_{\substack{q>1\\2\nmid q}}\ \sum_{\chi\in\X_j(q)}
 L\left(\frac{1}{2},\chi\right)\Phi\left(\frac{q}{Q}\right),\qquad
 \mm(Q;\Phi)=\mm_0(Q;\Phi)+\mm_1(Q;\Phi).
\]
We write $\widehat\Phi(s)=\int_0^\infty\Phi(x)x^s\frac{\dd x}{x}$.

\begin{theorem}\label{th:main}
Assume the generalized Riemann hypothesis (GRH) for Dirichlet
$L$-functions and finite order Hecke $L$-functions over $\Q(i)$.
For $\Phi\in C_c^\infty(0,\infty)$ and $\eps>0$, we have
as $Q\to\infty$
\begin{align}
 \mm(Q;\Phi)
 &= C_4\widehat\Phi(1)Q\notag\\
 &\quad+Q^{\frac{3}{4}}\left\{
 B_2\widehat\Phi\left(\frac{3}{4}\right)\log Q+B_2\widehat\Phi'\left(\frac{3}{4}\right)
      +B_1\widehat\Phi\left(\frac{3}{4}\right)\right\}
 +O_{\Phi,\eps}(Q^{\frac{7}{10}+\eps}).\label{eq:main}
\end{align}
Here $C_4>0$ and $B_2<0$ are given by \eqref{eq:mainconstant}
and~\eqref{eq:B}, respectively. We have $B_1=B_{1,0}+B_{1,1}$
with $B_{1,j}$ real and given by~\eqref{eq:B1}.
For $\mm_j(Q;\Phi)$ the same formula holds with
$(C_4,B_2,B_1)$ replaced by
\begin{equation}\label{eq:splitmain}
 \left(\frac{2+(-1)^j}{4}\,C_4,\ \Ind_{j=0} B_2,\ B_{1,j}\right).
\end{equation}
\end{theorem}

The even characters account for three quarters of the main term
and the entire logarithmic term. The coefficient $B_{1,1}$ for
the odd characters may vanish.

To describe the origin of $B_2$, we consider the Fourier
coefficients of quartic metaplectic theta functions over
$\Q(i)$ at positive rational integers.
Let $\beta_0=1$, $\beta_1=-1+2i$ and let $g(m,c)$ be the
quartic Gauss sum defined in Section~\ref{sec:gaussian}. For
$m\ge1$, put
\[
 \rho_j(m)=\Res_{z=\frac{5}{4}}
  \sum_{\substack{c\in\Z[i]\\c\equiv\beta_j\ (4)}}
      \frac{g(m,c)}{\N(c)^z},
 \qquad
 \avw(m)=\prod_{\substack{p\mid m\\p\equiv1\ (4)}}\frac{p}{p+2}.
\]
The residue is taken by meromorphic continuation. The weight
$\avw(m)$ arises from excluding rational prime divisors of
$c$ in the Dirichlet family (Proposition~\ref{prop:bridge}).

\begin{theorem}\label{th:theta}
Assume GRH as in Theorem~\ref{th:main}. For $j=0,1$,
$V\in C_c^\infty(0,\infty)$ and $\eps>0$, we have as $X\to\infty$
\begin{equation}\label{eq:metasum}
 \sum_{m\ge1}\avw(m)\rho_j(m)V\left(\frac{m}{X}\right)
 =a_j\widehat V\left(\frac{3}{4}\right)X^{\frac{3}{4}}+b_j\widehat V\left(\frac{1}{2}\right)X^{\frac{1}{2}}
   +O_{V,\eps}(X^{\frac{1}{4}+\eps}).
\end{equation}
The constants $a_j$ and $b_j$ are given by~\eqref{eq:aj}
and~\eqref{eq:meta}, respectively. We have $a_0,a_1>0$,
$b_0<0$ and $b_1=0$.
\end{theorem}

The two moments are related by $B_2=\frac{\Co b_0}{2}$, where
$\Co>0$ is given by~\eqref{eq:Co}. The leading term
in~\eqref{eq:metasum} yields the following nonvanishing result.

\begin{corollary}\label{cor:squarefree}
Assume GRH as in Theorem~\ref{th:main}. For $j=0,1$ and
any $\eps>0$, we have
\[
 \#\{1\le n\le X:\ n\text{ is squarefree and }\rho_j(n)\ne0\}
       \gg_\eps X^{\frac{1}{2}-\eps}.
\]
\end{corollary}

\smallskip\noindent
\textit{The constants.}
For the main term in~\eqref{eq:main}, put
\begin{align}
 \mathfrak c_4&=\frac{\pi}{8}
 \prod_{p\equiv1\ (4)}(1-3p^{-2}+2p^{-3})
 \prod_{p\equiv3\ (4)}(1-p^{-2}),\notag\\
 C(w)&=\mathfrak c_4\,\zeta(4w)
  \prod_{p\equiv1\ (4)}
    \left(1-\frac{2p^{-4w}}{p+2}\right),
 \qquad C_4=C\left(\frac{1}{2}\right).\label{eq:mainconstant}
\end{align}
For the logarithmic term, we have
\begin{align}
 E&=\prod_{p\equiv1\ (4)}
 \left(1-\frac{2(2+p^{-\frac{1}{2}})}
 {p(p+2)(1+p^{-\frac{1}{2}}+p^{-1})}\right),\notag\\
 B_2&=\frac{\sqrt\pi\,\mathfrak c_4}{16}
    \frac{\Gamma\left(\frac{1}{4}\right)}{\Gamma\left(\frac{3}{4}\right)}
    \frac{\zeta\left(\frac{1}{2}\right)}{\zeta\left(\frac{3}{2}\right)}E.\label{eq:B}
\end{align}
The Euler products for $\mathfrak c_4$, $C_4$ and $E$ converge
absolutely with positive factors. Thus $\zeta\bigl(\frac{1}{2}\bigr)<0$ gives
$B_2<0$. For nonzero nonnegative $\Phi$ we have
$\widehat\Phi\bigl(\frac{3}{4}\bigr)>0$, so the secondary term in~\eqref{eq:main}
is strictly negative for all sufficiently large $Q$.
We obtain $B_{1,j}$ either by differentiating~\eqref{eq:derivative}
or by taking finite parts along the two polar lines
in~\eqref{eq:twolines}, as in~\eqref{eq:B1}.

\subsection{Comparison with earlier work}
For the family $\X(q)$, Gao and Zhao~\cite[Theorem~1.1]{GZ1}
obtained the main term in~\eqref{eq:main} with error
$O_{\Phi,\eps}(Q^{\frac{9}{10}+\eps})$ under the Lindel\"of hypothesis.
Their work on the shifted first moment via double Dirichlet
series gives the same exponent under the generalized Lindel\"of
hypothesis~\cite[Theorem~1.1]{GZ}. In~\cite[Theorem~1.1]{Hong}
we reduced the exponent to $\frac{49}{58}$ under GRH by retaining the
M\"obius coefficients in the sum over rational divisors of the
Gaussian modulus. Since
$\frac{7}{10}<\frac{3}{4}<\frac{49}{58}$, Theorem~\ref{th:main} separates both the
$Q^{\frac{3}{4}}\log Q$ and $Q^{\frac{3}{4}}$ terms under the same GRH assumptions.

A similar logarithmic term occurs in the quartic first moment
over $\mathbb F_{q_0}(T)$ with $q_0\equiv3\bmod4$.
For $3\mid g$ and $X=q_0^{\frac{2g}{3}}$, the secondary term
in~\cite[Theorem~1.1]{FF} is $X^{\frac{3}{4}}(a_r\log X+b_r)$,
where $g$ is the genus and $a_r<0$ in each residue class
$r\equiv \frac{g}{3}+1\bmod4$. The complete average of Gauss sums
there suggests the average over rational frequencies used here.

\smallskip\noindent
\textit{Hecke characters.}
Diaconu, Ion, Pa\c{s}ol and Popa (DIPP)~\cite[Theorems~B and~E]{DIPP}
study Hecke characters of order $r$ over number fields containing
the $2r$-th roots of unity. They average over ideals $\mathfrak a$
by norm, omitting Euler factors at a fixed set of places.
For $r=4$ their unconditional first moment formula is
\[
 C_W X+F_W X^{\frac{3}{4}}+O_{W,\eps}(X^{\delta+\eps}),\qquad
 \delta=
 \begin{cases}
  \frac{11}{14} &\text{for squarefree $\mathfrak a$},\\
  \frac{7}{11}  &\text{for fourth-power-free $\mathfrak a$}.
 \end{cases}
\]
Only in the latter case is the error smaller than $X^{\frac{3}{4}}$.
The possible pole at $\frac{3}{4}$ in that case is simple and $F_W$
comes from a residue
of the Kubota series~\cite[Proposition~10.9.2 and
Theorem~10.11.2]{DIPP}.

DIPP discuss the case of $\Q(i)$, which does not contain the
eighth roots of unity, in~\cite[Remark~1.4.1]{DIPP}. Over
$\Q(i)$, Castillo, de Faveri and Dunn~\cite[Theorem~1.2 and
Propositions~1.4 and~1.5]{CDF} use twisted first and second
moments to prove that a positive proportion of the quartic
Hecke central values with squarefree parameters
$c\equiv1\bmod (1+i)^7$ are nonzero.

In our Dirichlet family the squarefree Gaussian parameter $c$
must also be free of rational prime divisors. Thus at
$p=\pi\bar\pi$ at most one of $\pi,\bar\pi$ may divide $c$.
Moreover, $L(w,\chi_c)$ is a sum over rational integers $m$.
The identity $\N(m)=m^2$ gives rise to the second polar line
in~\eqref{eq:twolines}.

In the second moment over fourth power free ideals, DIPP
insert the weight $\prod_{\mathfrak p^k\parallel\mathfrak a}k$
and obtain a term $X^{\frac{3}{4}}S_W(\log X)$ with $\deg S_W\le1$
and error $O_{W,\eps}(X^{\frac{5}{7}+\eps})$~\cite[Theorem~D]{DIPP}.
For squarefree ideals over fields containing the eighth roots
of unity, de Faveri~\cite[Theorem~1.4]{deFaveri} obtains
$XP_{4,W}(\log X)+O_{W,\eps}(X^{\frac{56}{65}+\eps})$ unconditionally,
with $P_{4,W}$ linear. Here the logarithm occurs in the main
term of a second moment. In~\eqref{eq:main} it occurs in the
secondary term of a first moment.

For the squarefree cubic Hecke family
over $F\supseteq\Q(\sqrt{-3})$, his second moment formula
\cite[Theorem~1.3 and footnote~5]{deFaveri} is
\[
 XP_{3,W}(\log X)+X^{\frac{5}{6}}Q_W(\log X)+O_{W,\eps}(X^{\frac{3}{4}+\eps}).
\]
This allows $Q_W\equiv0$. For the natural family over
$\Q(\sqrt{-3})$ and nonzero nonnegative $W$, the coefficient
of $\log X$ in $Q_W$ is positive~\cite[Theorem~1.2]{HongCubic}.

A different coincidence of poles occurs in Hamdar's cubic
Hecke first moment over squarefree Eisenstein integers
congruent to $1\bmod9$~\cite[Theorem~1.2 and Remark~1.3]{Hamdar}.
For $0\le w\le1$, $w\ne\frac{1}{3}$, the powers in his unconditional
formula are $X$ and $X^{\frac{4}{3}-w}$. At $w=\frac{1}{2}$ he obtains an
$X^{\frac{5}{6}}$ term with error $O_{W,\eps}(X^{\frac{4}{5}+\eps})$.
At $w=\frac{1}{3}$ the powers coincide, giving a main term of order
$X\log X$. In~\eqref{eq:main} the two secondary poles coincide
at $w=\frac{1}{2}$ and the main pole remains simple.

Over $\Q$, \v{C}ech~\cite{Cech} obtains a term of order
$Q^{\frac{1}{3}}\log Q$ in the quadratic first moment under the Riemann
hypothesis and the generalized Lindel\"of hypothesis. For
primitive cubic characters the first moment under GRH has a
$Q^{\frac{5}{6}}$ term with negative coefficient for nonzero nonnegative
weights~\cite[Theorem~1.1]{HongCubic}.

\smallskip\noindent
\textit{Quartic theta coefficients.}
David, Dunn, Hamieh and Lin~\cite[Section~4]{DDHL} use
Suzuki's relations at square multiples~\cite{Suz} to study
quartic Gauss sums over Gaussian primes. By Rankin--Selberg
theory, de Faveri, Dunn and Hoffstein~\cite[Proposition~8.2]{DFH}
prove unconditionally, in their notation, that for
$u\equiv1\bmod (1+i)^3$,
\[
 \sum_{\substack{0\ne\nu\in(1+i)^{-2}\Z[i]\\\N(\nu)\le A}}
      |\tau_4(\nu;u)|^2\asymp A^{\frac{3}{4}}.
\]
They also give a lower bound for the second moment over
squarefree Gaussian indices for a suitable choice of local
data at $2$~\cite[Lemma~8.4]{DFH}. Under GRH, Theorem~\ref{th:theta}
averages the coefficients themselves over positive integers.
There are only $\lfloor\sqrt A\rfloor$ such indices among the
$\asymp A$ Gaussian integers of norm at most $A$.
Corollary~\ref{cor:squarefree} applies to each parity separately.

\subsection{Outline of the proof}\label{sec:method}
We study the double Dirichlet series
\[
 A_j(s,w)=\sum_{\substack{q>1\\2\nmid q}}
 \ \sum_{\chi\in\X_j(q)}\frac{L(w,\chi)}{q^s}.
\]
By Mellin inversion it suffices to continue $A_j\bigl(s,\frac{1}{2}\bigr)$ to
$\Re s>\frac{7}{10}$, with polynomial growth away from its poles,
and compute the principal parts. We keep $w$ free to separate
the two secondary poles.

\smallskip\noindent
\textit{The poles.}
On expanding $L(w,\chi)$, the projection onto parity $j$ gives
the arguments $n$ and $-n$ with weights $\frac{1}{2}$ and $\frac{(-1)^j}{2}$,
respectively. Since $(1+i)^4=-4$, the associated Hecke character
is principal precisely when $n=\ell^4$ in the first sum or
$n=4\ell^4$ in the second. Thus the residue at $s=1$ contains
the factor $\frac{1+(-1)^j4^{-w}}{2}$, giving the proportions $\frac{3}{4}$
and $\frac{1}{4}$ at $w=\frac{1}{2}$.

The functional equation of $L(w,\chi)$ gives
$A_j(s,w)=G_j(w)C_j(u,v)$, where $u=s+w$, $v=1-w$ and
$G_j\bigl(\frac{1}{2}\bigr)=1$. Writing the Gauss sums in $\Z[i]$, we obtain
two further possible polar lines,
\begin{equation}\label{eq:twolines}
 s+w=\frac{5}{4},\qquad 2s+w=2.
\end{equation}
The first is the pole $u=\frac{5}{4}$ of the quartic metaplectic
series. Its functional equation introduces the factor
$m^{2-2u}$ at an odd rational frequency $m$. Averaging the
reflected sums over $m$ gives the second line, $v+2u=3$.

\smallskip\noindent
\textit{The theta coefficients.}
By Proposition~\ref{prop:bridge},
\[
 \Res_{u=\frac{5}{4}} C_j(u,v)=\Co D_j(v),\qquad
 D_j(v)=\sum_{m\ge1}\frac{\avw(m)\rho_j(m)}{m^v}.
\]
The line $u=\frac{5}{4}$ meets $s=1$ at $v=\frac{3}{4}$ and $2s+w=2$ at
$v=\frac{1}{2}$. The corresponding residues
of $D_j(v)$ are $a_j$ and $b_j$ in Theorem~\ref{th:theta}.
To evaluate $b_j$ we first average the reflected Gauss sums
and then take the residue at $u=\frac{5}{4}$. This avoids evaluating
$\rho_j(m)$ individually. For $j=1$ the local average at the
prime above $2$ vanishes by Lemma~\ref{lem:dyadic}.

At $w=\frac{1}{2}$ we have
$\bigl(u-\frac{5}{4}\bigr)\bigl(v+2u-3\bigr)=2\bigl(s-\frac{3}{4}\bigr)^2$. Hence the coefficient of
$\bigl(s-\frac{3}{4}\bigr)^{-2}$ is $\frac{\Co b_j}{2}$. Differentiating
$Q^s\widehat\Phi(s)$ gives both the logarithm and
$\widehat\Phi'\bigl(\frac{3}{4}\bigr)$ in~\eqref{eq:main}. The finite parts
of the two residues in~\eqref{eq:twolines} determine $B_{1,j}$.

\smallskip\noindent
\textit{The error term.}
The difficulty in moving the line past $\frac{3}{4}$ lies in the sum
over the frequency $m$ and the M\"obius variable $d$
in~\eqref{eq:C}. For $m\asymp M$ and $d\asymp D$, consider
the sum $T_j(u;M,D)$ in~\eqref{eq:Tblock}. On $\Re u=\frac{5}{4}$,
apart from a factor $(MD)^\eps(1+|u|)^B$, we obtain the bounds
\[
 M^{-\frac{1}{2}}D^{-\frac{5}{2}}T_j(u;M,D)
 \ll \min\{M^{-\frac{1}{4}},\, M^{\frac{1}{4}}D^{-\frac{1}{2}}\}
 \le (MD)^{-\frac{1}{8}}.
\]
For the first bound we fix $d$ and apply a second Dirichlet
functional equation in $m$. The quadratic twist from the local
conditions cancels a reciprocity factor in~\eqref{eq:cancel}.
Summing absolutely over $d$ now gives no saving in $D$.
For the second bound we sum over both variables, retaining
$\mu(d)$. In both estimates we use GRH to bound the quotients
of $L$-functions in~\eqref{eq:joint} and~\eqref{eq:quot}.

In applying the metaplectic functional equation we fix the
local coefficients at $u$, interpolate in an auxiliary variable
$z$ and then set $z=u$. By~\eqref{eq:exponents}, on
$\Re u=\frac{5}{4}-\delta_1$ the exponent of each of $M$ and $D$ in
$M^{-\frac{1}{2}}D^{-2u}T_j(u;M,D)$ is at most
$-\frac{1}{8}+\frac{5\delta_1}{2}+\eps$. Thus we may take any
$0<\delta_1<\frac{1}{20}$, which gives $\Re s>\frac{7}{10}$ at $w=\frac{1}{2}$.

Throughout, GRH refers to the hypotheses of Theorem~\ref{th:main}.
Implied constants may depend on the strips under consideration
and on finitely many seminorms of the smooth weights.

\subsection{Organization of the paper}\label{sec:organization}
In Section~\ref{sec:reduction} we express $A_j(s,w)$ in terms
of quartic Gauss sums. Sections~\ref{sec:right}
and~\ref{sec:meta} treat the sums over rational integers and
the quartic metaplectic series, respectively. We combine these
estimates in Section~\ref{sec:continuation} to continue $A_j$.
In Section~\ref{sec:residues} we compute the residues at $s=1$
and $s+w=\frac{5}{4}$ and prove Theorem~\ref{th:theta} and
Corollary~\ref{cor:squarefree}. We evaluate the residue along
$2s+w=2$ in Section~\ref{sec:moving} and complete the proof of
Theorem~\ref{th:main} in Section~\ref{sec:proof}.

\section{The moment series and the conductor restriction}\label{sec:reduction}

We derive~\eqref{eq:C}, which expresses the conductor restriction
by a sum over rational divisors of the Gaussian modulus.

\subsection{Gaussian generators and Gauss sums}\label{sec:gaussian}
Let $K=\Q(i)$, $\OO=\Z[i]$, $\lambda=1+i$,
$\kappa=\lambda^{-2}=\frac{1}{2i}$ and $e(t)=\exp(2\pi it)$.
We write $\zo(s)=(1-2^{-s})\zeta(s)$ and
$\zk(s)=(1-2^{-s})\zeta_K(s)$. Each odd ideal has a unique
primary generator $c\equiv1\bmod\lambda^3$. We take Gaussian
moduli and primes to be primary unless otherwise stated.
For odd $d\in\Z$, let $d^\circ=\pm d\equiv1\bmod4$. Put
\[
 \beta_0=1,\qquad \beta_1=1+\lambda^3=-1+2i,\qquad
 \epsilon(c)=\frac{\N c-1}{4}\pmod2.
\]
Thus $c\equiv\beta_j\bmod4$ if and only if $\epsilon(c)=j$.
For an odd prime $\pi$, the quartic residue symbol is given by
$\qs{x}{\pi}\equiv x^{\frac{\N\pi-1}{4}}\bmod\pi$. We extend it
multiplicatively, setting it equal to zero on nonunits.
For $n\in\Z$ put $\chi_c(n)=\qs{n}{c}$. The two primes above
$p\equiv1\bmod4$ give the two conjugate quartic characters
modulo $p$. Hence the Chinese remainder theorem identifies
$\X_j(q)$ with the squarefree $c\equiv\beta_j\bmod4$ of norm
$q$ having no rational prime divisor~\cite[Lemma~2.2]{GZ1}.
We have $\chi_c(-1)=(-1)^j$ and $\chi_c(n)^2=\left(\frac{n}{q}\right)$, the
Jacobi symbol.

For $0\ne l\in\OO$ define
\[
 g(l,c)=\sum_{x\bmod c}\qs{x}{c}e\left(\Im\left(\frac{lx}{c}\right)\right),
 \qquad
 g_k(\nu,c)=\sum_{x\bmod c}\left(\frac{x}{c}\right)_{\!k}e\left(\Tr\left(\frac{\nu x}{c}\right)\right)
 \quad(k=2,4),
\]
where $\nu\in\kappa\OO$ and $\left(\frac{x}{c}\right)_{\!2}=\qs{x}{c}^2$. Thus
$g(l,c)=g_4(\kappa l,c)$. For the unit modulus all sums are one.
For coprime primary $c_1,c_2$ we have
\begin{equation}\label{eq:crt}
 g(l,c_1c_2)=\qs{c_1}{c_2}\qs{c_2}{c_1}
      g(l,c_1)g(l,c_2).
\end{equation}
We use quartic reciprocity in the form
$\qs{c_1}{c_2}=(-1)^{\epsilon(c_1)\epsilon(c_2)}\qs{c_2}{c_1}$
and the supplementary laws of \cite[Section~3]{DDHL}.

\begin{lemma}\label{lem:gauss}
Let $c$ represent $\chi_c\in\X_j(q)$ and put
$\tau(\chi)=\sum_{a\bmod q}\chi(a)e\bigl(\frac{a}{q}\bigr)$. Then
\begin{equation}\label{eq:tau}
 g(1,c)=i^{-j}\tau(\chi_c),\qquad
 g(m,c)=\overline{\chi_c(m)}\,g(1,c)\quad(m\in\Z).
\end{equation}
For odd squarefree $d>0$ and any odd primary modulus $c$, we have
\begin{align}
 g(m,d^\circ)&=d &&\text{if }(m,d)=1,\notag\\
 g(m,d^\circ c)&=d\,g(md^2,c)
     &&\text{if }(d,c)=(m,d)=1.\label{eq:rational}
\end{align}
\end{lemma}
\begin{proof}
Write $c=A+Bi$ and $B=2^k b$ with $b$ odd. Under the
isomorphism $\Z/q\Z\simeq\OO/(c)$ the additive character
becomes $e\bigl(-\frac{Bn}{q}\bigr)$. To prove~\eqref{eq:tau} it thus suffices
to show that $\chi_c(-B)=i^j$.
The quartic symbol on coprime rational arguments with odd
denominator is trivial. Indeed, the two symbols above a split
prime are conjugate, and at an inert prime the symbol is
trivial on $\mathbb F_p^\times$. By reciprocity,
$\qs{b^\circ}{c}=\qs{c}{b^\circ}=\qs{A}{b^\circ}=1$. Write
$c\equiv1+j\lambda^3+\sum_{\nu=4}^6 a_\nu\lambda^\nu
\bmod\lambda^7$ with $a_\nu\in\{0,1\}$. Since $2=-i\lambda^2$,
\cite[Section~3]{DDHL} gives
\[
 \qs{2}{c}=\qs{i}{c}^{-1}\qs{\lambda}{c}^2
     =i^{-j}(-1)^{a_5}=i^{-\frac{B}{2}},
\]
where $B\equiv2j-4a_5\bmod8$. Hence $\chi_c(-B)=1$ for
$k\ge2$ and $\chi_c(-B)=i$ for $k=1$, in the latter case
for either odd residue class of $b\bmod4$.

For an odd rational prime $p$, we group the terms of
$g(m,p^\circ)$ by the imaginary part of the residue.
The multiplicative character sums to $p-1$ on the real line.
By scaling and orthogonality it sums to $-1$ on each of the
other $p-1$ lines. For $p\nmid m$ the additive character on
these lines is nontrivial, whence $g(m,p^\circ)=p$.
The first identity in~\eqref{eq:rational} follows from~\eqref{eq:crt}.
For the second, since $\epsilon(d^\circ)=0$, the cross factor
$\qs{d^\circ}{c}^2$ replaces $m$ by $md^2$ in $g(m,c)$.
\end{proof}

Let $P=\N\pi$, $a\ge1$ and $t=\ord_\pi l$. For $4\nmid a$,
$g(l,\pi^a)$ vanishes unless $t=a-1$, in which case it equals
\begin{equation}\label{eq:pp}
 P^{a-1}\sum_{x\bmod\pi}\qs{x}{\pi}^{a}
       e\left(\Im\left(\frac{l}{\pi^{a-1}}\frac{x}{\pi}\right)\right).
\end{equation}
If $4\mid a$, the values for $t<a-1$, $t=a-1$ and $t\ge a$ are
$0,-P^{a-1}$ and $P^a(1-P^{-1})$, respectively. These formulas
follow by summing first over lifts modulo $\pi$. Thus for
$(l,c)=1$ only squarefree $c$ contribute. If $p^b\Vert\N c$,
the absolute value of the $p$-part of $g(l,c)$ is at most
\begin{equation}\label{eq:major}
 \mathcal G(p,b)=
 \begin{cases}
 p^{\frac{1}{2}}&b=1,\\
 p^{\frac{3}{2}}&b=2,\\
 p^b&b\ge3.
 \end{cases}
\end{equation}
For $b=2$ an inert prime or a conjugate pair contributes at most $p$.
There are at most $b+1$ ideals of norm $p^b$, so the majorant
$\prod_{p^b\Vert\N c}\mathcal G(p,b)$ is summable against
$\N(c)^{-\sigma}$ for every $\sigma>\frac{3}{2}$.

\subsection{The Dirichlet functional equation}
Set $\uh=\frac{5}{4}$, and write
\begin{align}
 G_j(w)&=\pi^{w-\frac{1}{2}}
 \frac{\Gamma\left(\frac{1-w+j}{2}\right)}{\Gamma\left(\frac{w+j}{2}\right)},\notag\\
 C_j(u,v)&=\sum_{\substack{q>1\\2\nmid q}}
   \ \sum_{\chi\in\X_j(q)}
       \frac{i^{-j}\tau(\chi)L(v,\bchi)}{q^u}.\label{eq:Cdef}
\end{align}
The functional equation for primitive characters yields
\begin{equation}\label{eq:AFE}
 A_j(s,w)=G_j(w)C_j(u,v),\qquad u=s+w,\quad v=1-w.
\end{equation}
In particular $G_j\bigl(\frac{1}{2}\bigr)=1$. Put
\begin{align}
 F_j(z,l)&=\zk(4z-3)\sum_{c\equiv\beta_j\ (4)}
                     \frac{g(l,c)}{\N(c)^z},\notag\\
 H_j(u,l)&=\sum_{\substack{c\equiv\beta_j\ (4)\\(c,l)=1}}
                     \frac{g(l,c)}{\N(c)^u}.\label{eq:FH}
\end{align}
By~\eqref{eq:major}, the series converge absolutely for
$\Re z>\frac{3}{2}$ and $\Re u>\frac{3}{2}$, respectively. The zeta factor
in $F_j$ is the one in the metaplectic functional equation.
For $\Re u>\frac{3}{2}$ and $\Re v>1$, M\"obius inversion gives
\begin{equation}\label{eq:C}
 C_j(u,v)+\Ind_{j=0}\zeta(v)=
 \sum_{m\ge1}\frac{1}{m^v}
 \sum_{\substack{d\ge1\\(d,2m)=1}}
       \mu(d)d^{1-2u}H_j(u,md^2).
\end{equation}
Indeed, for squarefree $c$ coprime to $m$ we sum $\mu(d)$
over its positive rational divisors. Removing $d^\circ$ leaves
a modulus prime to $d$ in the same parity class. We now
apply~\eqref{eq:rational}. The unit modulus contributes
$\Ind_{j=0}\zeta(v)$.

\subsection{Removing the coprimality conditions}\label{sec:local}
To express $H_j$ in terms of $F_j$, fix $\pi\nmid2l_0$ and
write $P=\N\pi$, $\epsilon=\epsilon(\pi)$. Denote by
$\mathsf F_e$ the series at $l_0\pi^e$ including $\zk(4u-3)$,
and by $\mathsf H_e$ the same series with $\pi$ excluded
from the modulus. We allow common exclusions at other primes.
Pair parity $j$ at $e=2$ with $j+\epsilon\bmod2$ at $e=0$.
Then
\begin{align}
 \mathsf F_0&=\mathsf H_0+A\mathsf H_2,\quad
 \mathsf F_2=\mathsf H_2+B\mathsf H_0,\quad AB=P^{3-4u},\notag\\
 A&=(-1)^{\epsilon j}P^{-u}g(l_0,\pi),\qquad
 B=(-1)^{\epsilon j}P^{2-3u}\overline{g(l_0,\pi)}.
 \label{eq:localAB}
\end{align}
With $\Delta_P=1-P^{3-4u}$ we obtain
\begin{align}
 \mathsf H_1&=\frac{\mathsf F_1}
                   {1+P^{1-2u}g_2(\kappa l_0,\pi)},&
 \mathsf H_2&=\frac{\mathsf F_2-B\mathsf F_0}{\Delta_P},
 \notag\\
 \mathsf H_3&=\frac{\mathsf F_3}{\Delta_P},&
 \mathsf H_e&=\frac{\mathsf F_e-P^{4-4u}\mathsf F_{e-4}}
                         {\Delta_P}\quad(e\ge4).
 \label{eq:inverse}
\end{align}
Except for the coupled pair, the parity is unchanged.

By~\eqref{eq:pp} the only positive valuations of the modulus
in~\eqref{eq:localAB} are $1$ and $3$, respectively.
For valuation $1$ the cross factor in~\eqref{eq:crt} is
$(-1)^{\epsilon j}$ times the quadratic symbol, which multiplies
the frequency by $\pi^2$. For valuation $3$ the prime sum
in~\eqref{eq:pp} is $(-1)^\epsilon\overline{g(l_0,\pi)}$.
Combining this sign with $(-1)^{\epsilon(j+\epsilon)}$ from
reciprocity gives $(-1)^{\epsilon j}$ again.

For $e=1,3$ the only positive valuations are $2,4$, respectively,
and both cross factors equal one. For $e\ge4$ we have
$\mathsf H_e=\mathsf H_{e-4}$. The terms of valuation at least
five are $P^{4-4u}$ times those of positive valuation at $e-4$.
The term of valuation four is $(1-P^{-1})P^{4-4u}\mathsf H_e$.
Subtracting gives the last identity in~\eqref{eq:inverse}.

\subsection{Mellin weights}
Let $U,V\in C_c^\infty(0,\infty)$ and $\D=x\partial_x$.
We use the weights and polynomial
\begin{align}
 W_z&=(\D+1)(\D+2-z)(\D+3-2z)U,\notag\\
 P(z,v)&=(1-v)(2-z-v)(3-2z-v).
 \label{eq:W}
\end{align}
Then $\widehat W_z(v)=P(z,v)\widehat U(v)$. Writing $W_z[U]$
for $W_z$, we have
\begin{equation}\label{eq:reflectweight}
 x^{2-2z}W_z[U](x)=W_{2-z}[x^{2-2z}U](x).
\end{equation}
Thus the Mellin zeros at $1$ and $2-z$ persist under reflection
with $z$ replaced by $2-z$. We take all smooth weights to have
support in fixed compact subintervals of $(0,\infty)$. For a
nonempty sum, any scale below one is bounded away from zero.
Rescaling the weight then allows us to take this scale to be
one with bounded seminorms.

\section{Averages over the rational variables}\label{sec:right}

We estimate the sums over the frequency, first for fixed $d$
and then with $d$ varying. For $\Re z>\frac{3}{2}$ and a function
$\eta$ of the primary residue class of $c\bmod\lambda^7$ with
$|\eta|\le1$, put
\[
 \F_\eta(z,l)=\zk(4z-3)\sum_{c\ {\rm primary}}
                   \frac{\eta(c)g(l,c)}{\N(c)^z}.
\]
We shall apply the estimates to four characteristic functions
$\eta$. In bounds, $B$ denotes a constant that may vary from
line to line.

\subsection{Bounds under GRH}
For a primitive Dirichlet or Hecke character $\xi$ of conductor
norm $N$, put $F(s)=L(s,\xi)\left(\frac{s-1}{s+1}\right)^{\delta_\xi}$,
where $\delta_\xi=1$ for $\xi$ principal and zero otherwise.
Under GRH, for any $\eta,\eps>0$ we have
\begin{equation}\label{eq:grh}
 |F(s)|+\left|\frac{1}{F(s)}\right|\ll_{\eta,\eps}(N(2+|\Im s|))^\eps
                         \qquad\left(\Re s\ge\frac{1}{2}+\eta\right).
\end{equation}
Indeed, take $0<\eta<\frac{1}{2}$ and choose the branch of $\log F$
in $\Re s>\frac{1}{2}$ tending to zero as $\Re s\to\infty$. The
polynomial bound from the functional equation~\cite[Chapter~5]{IK}
and the Borel--Carath\'eodory theorem on discs about $2+it$ of
radii $\frac{3}{2}-\frac{\eta}{4}$ and $\frac{3}{2}-\frac{\eta}{2}$ give
$\left|\log F\left(\frac{1}{2}+\frac{\eta}{2}+it\right)\right|\ll_\eta\log(N(2+|t|))$.
On $\Re s=2$ the logarithm is bounded. Applying the three-lines
theorem to $e^{(s-it)^2}\log F(s)$ gives
$|\log F(\sigma+it)|\ll_\eta(\log(N(2+|t|)))^{1-c_\eta}$
for $\frac{1}{2}+\eta\le\sigma\le2$ and some $c_\eta>0$.
This proves~\eqref{eq:grh}. For imprimitive characters the
omitted Euler factors cost at most an arbitrarily small power
of the modulus.

\subsection{A second Dirichlet functional equation}
Let $\mathscr R$ consist of the squarefree positive rational
integers supported on primes $1\bmod4$. For $r\in\mathscr R$
and real $t_0$ put
\[
 \psi_r(b)=\left(\frac{b}{r}\right),\qquad
 a_{t_0}(r)=\mu(r)\prod_{p\mid r}\frac{2}{(1-p^{-2-4it_0})^2}.
\]
The coefficients $a_{t_0}(r)$ arise in~\eqref{eq:split} when
both primes above $p$ divide the frequency exactly once. We
shall need cancellation in the sum over $r$.

\begin{lemma}\label{lem:short}
Let $0<\delta<\frac{1}{8}$ and $\Re z=\frac{3}{2}+\delta$.
Fix $0\ne L\in\OO$ and even integers $S_0\mid S$ such that
$\rad(\N L)\mid S$. Let $\xi$ be a Dirichlet character of
conductor $J$ with modulus supported on the primes of $S_0$,
and $\omega$ a Dirichlet character. Both moduli are at most
$S^A$ for a fixed $A$. Suppose $X\ge1$ and $1\le R\ll X$.
If $\widehat W(1)=\widehat W(2-z)=0$, then
\begin{align}
 &\sum_{\substack{r\in\mathscr R\\(r,S)=1}}
   \frac{a_{t_0}(r)\omega(r)}{r^{1+2it_0}}V\left(\frac{r}{R}\right)
   \sum_{(b,S_0)=1}\xi(b)\psi_r(b)W\left(\frac{rb}{X}\right)\F_\eta(z,Lrb)
 \notag\\
 &\hspace{25mm}\ll_{\delta,\eps,A}
      (SX(1+|t_0|))^\eps J^{\frac{1}{2}}(1+|z|)^B.\label{eq:short}
\end{align}
The bound also holds for the single term $r=1$ without $V\bigl(\frac{1}{R}\bigr)$.
\end{lemma}

\begin{proof}
We write $W=(\D+1)(\D+2-z)U_0$. Indeed, if $\widehat g(a)=0$,
then $x^{-a}\int_0^x g(t)t^a\frac{\dd t}{t}$ is a compactly supported
solution of $(\D+a)f=g$. Since $1\ne2-z$, two such integrations
give $U_0$ with seminorms bounded polynomially in $|z|$. Fixing
$U_0$ makes the weight holomorphic in $z$, so we may first
work with $\Re z$ large and then continue to $\Re z=\frac{3}{2}+\delta$.

\smallskip\noindent
\emph{The primitive part of the Gaussian modulus.}
By Mellin inversion the inner sum in~\eqref{eq:short} equals
\[
 \frac{\zk(4z-3)}{2\pi i}\int_{\Re x=2}
 \widehat W(x)\left(\frac{X}{r}\right)^x
 \sum_{c\ {\rm primary}}\frac{\eta(c)}{\N(c)^z}
 \sum_{(b,S_0)=1}\frac{\xi(b)\psi_r(b)g(Lrb,c)}{b^x}\dd x.
\]
For fixed $r$, write $c=c_0 f$, putting in $c_0$ precisely
the primes above $p\nmid Sr$ with $\ord_p\N c=1$.
Thus $(\N c_0,\N f)=1$. Put $q=\N c_0$ and $\chi=\chi_{c_0}$,
allowing $q=1$. The Gauss sum at $c_0$ contributes
\begin{equation}\label{eq:part}
 i^{-\epsilon(c_0)}\tau(\chi)
      \overline{\qs{L}{c_0}}\,\bchi(r)\bchi(b).
\end{equation}
By reciprocity the cross factor in~\eqref{eq:crt} is a ray
character in $c_0$ for fixed $f$. We expand $\eta(c_0f)$ and
the parity conditions in characters.

At $\pi^a\Vert f$, \eqref{eq:pp} and the formula for $4\mid a$
prescribe either the valuation of $b$ at the underlying rational
prime or a lower bound for it. We intersect the conditions at
conjugate primes and discard empty intersections. Extracting
the least allowed powers gives $b=b_0b'$. At an exact valuation
the prime cannot divide $b'$. At a lower bound the Gauss sum is
constant and $b'$ is unrestricted. In particular,
\[
 b_0\mid \N f,\qquad (b_0,S_0r)=1.
\]
For $p\mid S$, $p\nmid S_0$, the only restrictions on $b$
come from these local conditions. There are boundedly many
choices per prime. The remaining dependence of $g(Lrb,f)$
on $b'$ is through a character of conductor dividing $\rad(\N f)$.

Write $r=r_1r_0$ with $r_1\mid\rad(\N f)$ and $(r_0,S\N f)=1$.
For fixed $r_1$ and fixed valuation conditions the local
coefficients at $f$ also depend on $r_0$ through Dirichlet
characters. The series in $b'$ takes the form
\begin{equation}\label{eq:induced}
 L(x,\chi')\prod_{p\mid D_0}(1-\chi'(p)p^{-x}),
 \qquad \chi'=\bchi\psi_{r_0}\xi_0,\qquad D_0\mid\rad(S_0\N f).
\end{equation}
Here $\xi_0$ is the primitive character inducing the product
of $\xi$, $\psi_{r_1}$ and the local characters at $f$. Its
conductor $J_0$ divides $J\rad(\N f)$ and $(J_0,qr_0)=1$.
The primes of $D_0$ account for $S_0$, the exact valuations
and the Euler factors lost on passing to $\xi_0$. In particular,
a prime of $r_1$ remains excluded even if the characters there
cancel. Expanding the finite product gives separate characters
in $r_0$ and $c_0$ for each divisor of $D_0$. By reciprocity,
$\psi_{r_0}(b_0)$ is also a character in $r_0$.

\smallskip\noindent
\emph{Cancellation of the mixed symbols.}
With $\Re z$ still large, we move the $x$-line to $-\eta_0$,
where $0<\eta_0<\min\bigl(\frac{\delta}{20},\frac{\eps}{100}\bigr)$. The zero
$\widehat W(1)=0$ cancels the possible pole at $x=1$.
As $\chi'=\bchi\psi_{r_0}\xi_0$ is primitive of conductor
$\mathfrak q=qr_0J_0$ and parity $a'$, its functional equation
gives
\[
 L(x,\chi')=i^{-a'}\tau(\chi')\mathfrak q^{-x}
                  G_{a'}(x)L(1-x,\overline{\chi'}).
\]
On multiplying by~\eqref{eq:part}, we use
\begin{align}
 \tau(\chi)\tau(\bchi)&=\chi(-1)q,\qquad
       \tau(\psi_{r_0})=\sqrt{r_0},\notag\\
 \bchi(r_0)^2\psi_{r_0}(q)&=
       \left(\frac{r_0}{q}\right)\left(\frac{q}{r_0}\right)=1.
       \label{eq:cancel}
\end{align}
One factor $\bchi(r_0)$ comes from~\eqref{eq:part}, the other
from $\tau(\chi')$. The remaining cross factors
$\bchi(J_0)\xi_0(q)\psi_{r_0}(J_0)\xi_0(r_0)$ separate.
Expanding $L(1-x,\overline{\chi'})$ in $n$, we find that,
apart from $(r_0,q)=1$ and the cutoff, the dependence on
$r_0,c_0$ is a finite sum of terms of the form
\begin{equation}\label{eq:kernel}
 \frac{a_{t_0}(r_0)\omega_1(r_0)}{r_0^{\frac{1}{2}+2it_0+2x}}\,
 \frac{\vartheta(c_0)}{q^{z+x-1}}.
\end{equation}
Here $\omega_1$ is a Dirichlet character and $\vartheta$ a
finite order Hecke character over $K$, with moduli of norm
bounded by a fixed power of $nS\N f$. Indeed the factors in
$c_0$ are symbols of fixed numerator, characters of the norm
and ray class characters. By reciprocity the odd part of the
conductor of $c_0\mapsto\qs{L}{c_0}$ divides the product of the
distinct odd primes of $L$, and $\left(\frac{a}{r_0}\right)$ for fixed $a$ is a
Dirichlet character in $r_0$. The two factors $r_0^{-x}$ come
from the cutoff and the conductor.

\smallskip\noindent
\emph{The joint Euler product.}
Applying Mellin inversion to $V\bigl(\frac{r_1r_0}{R}\bigr)$ with variable $y$,
we put $\ell=\frac{1}{2}+2it_0+2x+y$ and $k=z+x-1$. Summing
\eqref{eq:kernel} with the factor $r_0^{-y}$ gives
\begin{equation}\label{eq:joint}
 \frac{L_K(k,\vartheta)}
 {L(\ell,\omega_1)L(\ell,\omega_1\chi_{-4})}\,
             \mathcal E(\ell,k),
\end{equation}
where $\chi_{-4}$ is the nonprincipal character modulo four.
At an unramified split prime $p=\pi\bar\pi$ outside the
exclusions the local factor before extracting the $L$-functions is
\[
 1-\frac{2\omega_1(p)p^{-\ell}}{(1-p^{-2-4it_0})^2}
       +(\vartheta(\pi)+\vartheta(\bar\pi))p^{-k}.
\]
The condition $(r_0,q)=1$ removes the mixed term. At an
unramified inert prime the factor is one. The local errors are
\[
 O\bigl(p^{-2\Re\ell}+p^{-2\Re k}
     +p^{-\Re\ell-\Re k}+p^{-2-\Re\ell}\bigr).
\]
Thus $\mathcal E$ converges absolutely for $\Re k,\Re\ell>\frac{1}{2}$.
On smaller strips the exceptional primes contribute at most
$O_\nu((nS\N f)^\nu)$ for every $\nu>0$, since
$\prod_{p\mid m}(1+O(p^{-a}))\ll_{a,\nu}m^\nu$ for $a>0$.
For $r=1$ only the Hecke numerator and its local correction remain.

By GRH we may move the $y$-line to $\Re y=3\eta_0$ at a cost
of $\bigl(\frac{R}{r_1}\bigr)^{3\eta_0}$. Then $\Re\ell=\frac{1}{2}+\eta_0$.
We now continue to $\Re z=\frac{3}{2}+\delta$, where $\Re k>\frac{1}{2}$.
For principal $\vartheta$ the factor $2-z-x$ in $\widehat W(x)$
cancels the pole at $k=1$ before integration. The following
bounds justify the continuation.

\smallskip\noindent
\emph{Summation over $f$.}
On $\Re x=-\eta_0$ the $n$-series has weight $n^{-1-\eta_0}$.
We take $\nu$ sufficiently small in terms of $\eta_0$.
Apart from the conductor factors of exponent $\nu$, powers of
the vertical parameters and the cutoffs, the contribution of
$f,r_1,b_0$ is at most
\begin{equation}\label{eq:fcost}
 (\N f)^{-\frac{3}{2}-\delta}|g(Lrb,f)|\, b_0^{\eta_0}
 J_0^{\frac{1}{2}+\eta_0}|a_{t_0}(r_1)|r_1^{-1+\eta_0}.
\end{equation}
Here we bound the Gauss sum on the prescribed valuation class.
The omitted Euler factors contribute
$O_\nu((S\N f)^{\eta_0+\nu})$ and
$J_0^{\frac{1}{2}}\le J^{\frac{1}{2}}\rad(\N f)^{\frac{1}{2}}$.

Let $p\nmid S$ and $b_p=\ord_p\N f>0$. Then $b_p\ge2$,
since $b_p=1$ would require $p\mid r_1$ and the Gauss sum
would vanish. Before the small powers, \eqref{eq:major} gives
$p^{-1-2\delta}$ for $b_p=2$ and
$p^{-b_p\left(\frac{1}{2}+\delta\right)+\frac{1}{2}}$ for $b_p\ge3$. These bounds are
summable over the $O(b_p+1)$ ideals and the bounded number of
local choices. For $p\mid S$ the additional case $b_p=1$
contributes $p^{-\frac{1}{2}-\delta}$, hence $O_\nu(S^\nu)$ in the
product. Taking $\eta_0$ and then $\nu$ sufficiently small and
using the rapid decay of the Mellin transforms gives~\eqref{eq:short}.
\end{proof}

\subsection{Retaining the M\"obius sum}
Retaining $\mu(e)$ gives cancellation in the sum over $e$.
The following estimate also costs only a small power of the
conductor of the twist in $b$.

\begin{lemma}\label{lem:joint}
Let $S$ be even, $0\ne L\in\OO$, $\N L\mid S^A$, and let
$\xi,\omega$ be characters with moduli dividing $S^A$.
For $X,Y\ge1$, $\Re z=\frac{3}{2}+\delta$, $\delta>0$, and
$\widehat W(1)=0$, one has
\begin{align}
 &\sum_{\substack{(b,e)=1\\(be,S)=1}}
   \xi(b)\omega(e)\mu(e)e\,W\left(\frac{b}{X}\right)V\left(\frac{e}{Y}\right)\F_\eta(z,Lbe^2)
 \notag\\
 &\hspace{22mm}\ll_{\delta,\eps,A}
       (SXY)^\eps (1+|z|)^B X^{\frac{1}{2}}Y^{\frac{3}{2}}.\label{eq:jointedge}
\end{align}
\end{lemma}
\begin{proof}
We expand the series in $c$ and fix $N=\N c$. At each
$p\mid N$ prescribe $a_p=\ord_p b\ge0$ and
$t_p=\ord_p e\in\{0,1\}$, with $a_p t_p=0$ and both zero
if $p\mid S$. We sum over all admissible valuations even when
the Gauss sum imposes only a lower bound. Removing these powers
leaves $b',e'$ prime to $SN$. By~\eqref{eq:pp} the Gauss sum is
a character of $b'(e')^2$ of modulus dividing $\rad(N)$ times
a constant of absolute value at most
$\prod_{p^j\Vert N}\mathcal G(p,j)$.

We absorb $e$ into the weight at cost $Y$ and apply Mellin
inversion in $b,e$ with variables $x,y$. Including the
exclusions in the characters $\alpha,\beta$, we obtain
\begin{align}
 \prod_p\left(\frac{1}{1-\alpha(p)p^{-x}}-\beta(p)p^{-y}\right)
 =\frac{L(x,\alpha)}{L(y,\beta)}
  \prod_p\left(1+\frac{\alpha(p)\beta(p)p^{-x-y}}
                        {1-\beta(p)p^{-y}}\right).
 \label{eq:quot}
\end{align}
The last product converges absolutely for $\Re x,\Re y>\frac{1}{2}$.
By GRH we may move both lines to $\frac{1}{2}+\nu$, since
$\widehat W(1)=0$ cancels the possible pole of the numerator.
The moduli are bounded by a fixed power of $SN$ and the sum
over the prescribed powers contributes at most
\[
 \prod_{p\mid N}\frac{1+p^{-\frac{1}{2}}}{1-p^{-\frac{1}{2}}}\ll_\nu N^\nu.
\]
Taking $\nu$ and the exponents in the conductor bounds sufficiently
small in terms of $\delta$ and $\eps$, we obtain~\eqref{eq:jointedge}
by summing over $c$ using~\eqref{eq:major}.
\end{proof}

\section{Quartic metaplectic series}\label{sec:meta}

We use the functional equation of Eckhardt and Patterson twice.
It first extends the estimates of Section~\ref{sec:right} to a
strip. Averaging the reflected series over rational integers
then gives the residue $b_j$ in Theorem~\ref{th:theta}. The
vanishing of $b_1$ comes from the local matrix at $2$. We
compute $a_j$ in Section~\ref{sec:thetapr}.

\subsection{The functional equation of Eckhardt and Patterson}
Let $\varpi=1-i$, $d_0=3+2i$, and put
\[
 \mathcal B=\{1,5,d_0,5d_0\},\qquad
 \mathcal U=\{1,i,\varpi,i\varpi\}.
\]
Let $\OO_\lambda$ be the valuation ring of $K_\lambda=\Q_2(i)$.
In the basis $(i,d_0,5,\varpi)$ of
$K_\lambda^\times/K_\lambda^{\times4}$ write
$[x,y]=i^{\mathbf x^{t} E_0\mathbf y}$ for the quartic Hilbert
symbol, using column vectors of exponents modulo four. Then
\begin{equation}\label{eq:hilbert}
 E_0=\begin{pmatrix}0&3&2&0\\1&2&0&0\\2&0&0&1\\0&0&3&0\end{pmatrix}.
\end{equation}
By reciprocity $[c,c']=(-1)^{\epsilon(c)\epsilon(c')}$ on
primary units. For $b\in\{i,\varpi\}$ and odd primary $c$ we
have $[b,c]=\qs{b}{c}$, whence $[i,d_0]=-i$, $[i,5]=-1$,
$[\varpi,d_0]=1$ and $[\varpi,5]=-i$. The product formula
gives the trivial pairing on global units away from $\lambda$.
This yields~\eqref{eq:hilbert}. The determinant is odd and
$(1+\varpi^3\OO_\lambda)^4=1+\varpi^7\OO_\lambda$ by the
logarithm. Thus the unit group modulo fourth powers has order
$64$, proving the basis assertion.

For $x\in\mathcal B$, let $\F_x$ denote the series of
Section~\ref{sec:right} restricted to primary $c$ in the
dyadic square class $x$. The corresponding fourth power
classes are $xd_0^{2b}5^{2e}$, $b,e\in\{0,1\}$. Hence
\[
 F_j=\F_{d_0^j}+\F_{5d_0^j}.
\]
For $r=\kappa l$ and $h=z-1$ define
\begin{equation}\label{eq:T}
 T_r(x,y;h)=[x,-y]\sum_{b\in\mathcal U}\left[b,\frac{y}{x}\right]\,
      \frac{1}{16}\sum_{\theta^2=1}
        \chi_{xyb,\theta}\left(-\frac{r}{xyb}\right)^{-1}
              \Gamma_\lambda(h,\chi_{xyb,\theta}),
 \quad
 \chi_{t,\theta}(a)=[t,a]\theta(a).
\end{equation}
Here $\theta$ runs over the $16$ quadratic characters of
$K_\lambda^\times$, including the trivial one. If $f$ is the
conductor exponent of $\chi$ and $c_\chi=2^{-h}\chi(\varpi)$,
the local factors are
\begin{equation}\label{eq:localgamma}
 \Gamma_\lambda(h,\chi)=
 \begin{cases}
 \displaystyle\frac{c_\chi^{-2}}{2}
      \frac{1-(2c_\chi)^{-1}}{1-c_\chi},& f=0,\\[5pt]
 \displaystyle 2^{-1-f}c_\chi^{-2-f}
 \sum_{a\in(\OO/\varpi^f)^\times}
       \chi(a)e\left(-\Tr\left(\frac{a}{\varpi^{2+f}}\right)\right),& f>0.
 \end{cases}
\end{equation}
The complex factor is $\ga(h)=(2\pi)^{1-2h}\frac{\Gamma(h)}{\Gamma(1-h)}$.
We denote by $\N(l_{\rm odd})$ the norm of the part of $(l)$
prime to $\lambda$.

\begin{proposition}[Eckhardt--Patterson]\label{prop:EP}
The functions $(z-\uh)\F_x(z,l)$ are holomorphic and of finite
order in $\frac{1}{2}-\delta\le\Re z\le\frac{3}{2}+\delta$ for $0<\delta<\frac{1}{8}$.
They satisfy the meromorphic functional equation
\begin{equation}\label{eq:fullfe}
 \F_x(z,l)=\N(l_{\rm odd})^{-h}
 \frac{\ga(h)}{\ga(4h)\Gamma_\lambda(4h,1)}
 \sum_{y\in\mathcal B}T_{\kappa l}(x,y;h)\F_y(2-z,l).
\end{equation}
On the left boundary the coefficients of the reflected series,
apart from $\N(l_{\rm odd})^{-h}$, grow at most polynomially
in $|\Im z|$, uniformly in $l$.
\end{proposition}
\begin{proof}
We specialize~\cite[Theorems~1.3, 1.5 and 1.7, pp.~230, 233--234]{EP}
to $S=\{\lambda,\infty\}$. We take the trace character at
infinity and the opposite trace character on dyadic rationals
at $\lambda$. Since the different has exponent two, the latter
character is trivial on $\frac{\kappa l x}{c}$ for odd $c$ and $x\in\OO$.
Thus their Gauss sum at $r=\kappa l$ is $g(l,c)$ and
$\|r\|_S=\N(l_{\rm odd})$. Their spectral variable and zeta
factor are $h$ and $\zk(1+4h)$, respectively.

In the basis of~\cite[Definition~1.8]{EP} we take the
archimedean components of the representatives to be one.
The vector $\Phi_S(1,x)$ on p.~233 is then
\[
 4\sum_{b,e=0}^1\phi_{x d_0^{2b}5^{2e}}.
\]
Indeed, write a local square modulo fourth powers as
$i^{2a}\varpi^{2c}d_0^{2b}5^{2e}$. By the transformation law
for global $S$-units, removing the first two factors from the
index of $\phi$ cancels the corresponding Hilbert symbol in
$\Phi_S$. The last two factors pair trivially with primary
units. Summing over $a,c$ gives the same factor four on both
sides of the functional equation.

In the matrix of~\cite[p.~234]{EP} the local factor on squares
is the average over all extensions of the given character on
squares. These extensions differ by quadratic twists. Scaling the additive character by $-\frac{r}{xyb}$ gives
the inverse character in~\eqref{eq:T}. The resulting local
norm factors cancel the norm inside the matrix, leaving
$\|r\|_S^{-h}$ outside. The complex and finite gamma factors
are $\ga(h)$ and~\eqref{eq:localgamma}, respectively,
by~\cite[Theorem~1.5]{EP}. This proves~\eqref{eq:fullfe}.

For $\Re h\ge0$ the only possible pole is simple at $h=\frac{1}{4}$
by~\cite[Theorem~1.3]{EP}. For $\Re h<0$ the factor $\frac{1}{\ga(4h)}$
cancels the possible reflected pole at $h=-\frac{1}{4}$, and the other
factors are regular in the strip. The growth bound follows
from~\eqref{eq:localgamma} and Stirling's formula.
\end{proof}

To keep track of the factor at $2$ as $4h\to1$, we use
\begin{equation}\label{eq:tate}
 \frac{\zk(1-4h)}{\ga(4h)\Gamma_\lambda(4h,1)}
    =\zk(4h).
\end{equation}
This follows from the functional equation of
$\pi^{-s}\Gamma(s)\zeta_K(s)$ and~\eqref{eq:localgamma}.

\subsection{Bounds in the strip}
Let $\mathcal L(z)$ and $\mathcal T(z)$ denote the left sides
of~\eqref{eq:short} and~\eqref{eq:jointedge}, respectively,
with $\F_\eta$ replaced by $(z-\uh)\F_x$, $x\in\mathcal B$,
and $W$ by $W_z$ of~\eqref{eq:W}.

\begin{corollary}\label{cor:interp}
In the notation of Lemmas~\ref{lem:short} and~\ref{lem:joint},
assume $\N L\le S^A$. For $\frac{1}{2}\le\sigma=\Re z\le\frac{3}{2}$ we have
\begin{align}
 \mathcal L(z)&\ll_\eps
 (SX(1+|t_0|))^\eps(1+|z|)^B J^{\frac{1}{2}}
         \bigl(\N(L_{\rm odd})^{\frac{1}{2}}X\bigr)^{\frac{3}{2}-\sigma},
 \label{eq:inter}\\
 \mathcal T(z)&\ll_\eps (SXY)^\eps(1+|z|)^B X^{\frac{1}{2}}Y^{\frac{3}{2}}
         \bigl(\N(L_{\rm odd})^{\frac{1}{2}}XY^2\bigr)^{\frac{3}{2}-\sigma}.
 \label{eq:two}
\end{align}
The first estimate includes the version with just $r=1$.
\end{corollary}
\begin{proof}
Lemmas~\ref{lem:short} and~\ref{lem:joint} apply on
$\Re z=\frac{3}{2}+\delta$. On $\Re z=\frac{1}{2}-\delta$ we use~\eqref{eq:fullfe}.
The matrix depends on the odd rational variables only modulo
$16$, so a finite character expansion introduces twists of
bounded conductor. In $\mathcal L$ we extract
$\N(L_{\rm odd})^{1-z}X^{2-2z}$. By~\eqref{eq:reflectweight}
the remaining weight has both required Mellin zeros for the
parameter $2-z$. In $\mathcal T$ we extract a further
$Y^{4-4z}$ and replace $V(y)$ by $y^{4-4z}V(y)$. The seminorms
of the new weights grow at most polynomially in $|z|$.

The original sums are finite. Dividing by a suitable power of
$z+2$ and applying the three-lines theorem for functions of
finite order gives the asserted bounds with exponent
$\frac{3}{2}+\delta-\sigma$ throughout the enlarged strip. Taking
$\delta$ sufficiently small gives~\eqref{eq:inter} and~\eqref{eq:two}.
\end{proof}

The same argument without the two rational sums, using
\eqref{eq:major} on the right boundary, gives
\begin{equation}\label{eq:pointwise}
 (z-\uh)\F_x(z,l)\ll_\eps
  (1+|z|)^B\N(l_{\rm odd})^{\frac{1}{2}\left(\frac{3}{2}-\sigma\right)+\eps}
 \qquad\left(\frac{1}{2}\le\sigma\le\frac{3}{2}\right).
\end{equation}

\subsection{The local average at \texorpdfstring{$2$}{2}}\label{sec:dyadic}
For $a,j\in\{0,1\}$ and $y=1,5$ set
\[
 d_{j,a}(h;y)=\frac{1}{8}
 \sum_{\substack{m\bmod16\\m\ {\rm odd}}}
 \ \sum_{x\in\{d_0^j,5d_0^j\}}T_{\kappa 2^a m}(x,y;h).
\]
The columns $y=1,5$ correspond to rational moduli after
reflection. Their averages agree. Indeed, replacing $x,y,r$
by $5x,5y,25r$ preserves~\eqref{eq:T}, since $5$ pairs
trivially with primary units and $[25,\cdot]$ is quadratic.
Multiplication by $25$ permutes the odd classes modulo $16$.
Moreover, multiplying either primary index by a primary square
only translates $\theta$ by the corresponding quadratic
character in~\eqref{eq:T}. We henceforth omit $y$.

\begin{lemma}\label{lem:dyadic}
We have $d_{1,a}(h)=0$ and
\begin{align}
 16d_{0,0}(h)&=\frac{2^{6h}}{1-2^{-4h}}+2^{8h},&
 16d_{0,1}(h)&=\frac{2^{4h}}{1-2^{-4h}}.\label{eq:dyadicvar}
\end{align}
In particular
\begin{equation}\label{eq:matrix}
 \left(d_{j,a}\left(\frac{1}{4}\right)\right)_{j,a=0,1}
 =\frac{1}{4}\begin{pmatrix}1+\sqrt2&1\\0&0\end{pmatrix}.
\end{equation}
\end{lemma}
\begin{proof}
Take $y=1$, $x=d_0^j5^k$ and $b=i^r\varpi^s$, with
$k,r,s\in\{0,1\}$. Write the values of $\chi_{xb,\theta}$
on the ordered basis in~\eqref{eq:hilbert} as $i^{c_\nu}$,
$1\le\nu\le4$. The exponents modulo two are $(j,r,s,k)$.
Since $-1$ and $5$ generate the odd classes modulo $16$,
averaging over $m$ leaves precisely the characters trivial
on both. Thus $c_1$ is even and $c_3=0$, forcing $j=s=0$.
In particular, $d_{1,a}(h)=0$.

For $j=0$ the surviving exponent vectors run once through
$(2b',t,0,l)$ with $b'\in\{0,1\}$ and $t,l\bmod4$.
Here $r\equiv t$ and $k\equiv l\bmod2$. Since
$-\kappa 2^a=i^a\varpi^{2a-2}$, the contribution to $16d_{0,a}$
for fixed $b',t$ is
\begin{equation}\label{eq:phase}
 \sum_{l=0}^3(-1)^{l(t+1-a)+b'(a-t)}
       \Gamma_\lambda(h,\chi_{(2b',t,0,l)}).
\end{equation}
For $b'=t=0$, summing the unramified formula
in~\eqref{eq:localgamma} over the fourth roots of unity gives
$\frac{2^{2h(1-a)}}{1-2^{-4h}}$, initially for $\Re h>0$ and then
by meromorphic continuation.

Otherwise the conductor exponent $f$ is $2$ for $(b',t)=(1,0)$,
$4$ for $t=2$ and $6$ for $t$ odd. Indeed, the unit groups
modulo $\varpi^2,\varpi^4,\varpi^6$ are generated by $i$,
by $i,d_0$ and by $i,d_0,5$, respectively. The valuations of
$i-1,d_0-1,d_0^2-1$ are $1,3,5$, respectively, and
$5\in1+\varpi^4\OO_\lambda$. The sum over $l$ vanishes unless
$f\equiv2(t-a)\bmod4$. In the remaining cases the unit sums
in~\eqref{eq:localgamma} are
\begin{equation}\label{eq:unitsums}
 -2\quad(f=2),\qquad 4\quad(f=4),\qquad
 8(-1)^{b'}\quad(f=6).
\end{equation}
For $f=2$ the two units are $1,i$ and the additive character
on $A+Bi$ is $(-1)^A$. For $f=4$ use $i^e d_0^v$ with
$0\le e<4$, $0\le v<2$. The character $e\bigl(-\frac{B}{4}\bigr)$ cancels the
two odd powers of $i$ for each $v$, while each even power
contributes one after multiplication by $(-1)^v$.
For $f=6$ use $i^e d_0^v5^w$ with $0\le e,v<4$ and $0\le w<2$.
The additive character is $e\bigl(-\frac{A}{8}\bigr)$. Summing over $w$ cancels
the even powers of $i$. Since $\Im(d_0^v)\equiv2v\bmod8$, we obtain
\[
 4(-1)^{b'}\sum_{v=0}^3 i^{tv}\cos\left(\frac{\pi v}{2}\right)=8(-1)^{b'}.
\]
Substitution in \eqref{eq:phase} gives a total ramified
contribution of $2^{6h}+2^{8h}$ for $a=0$ and $2^{4h}$ for
$a=1$. Adding the unramified terms proves \eqref{eq:dyadicvar}.
\end{proof}

\subsection{The Dirichlet series of the quartic theta coefficients}
For $0\ne l\in\OO$ we extend the notation of
Theorem~\ref{th:theta} by setting
\[
 \rho_j(l)=\frac{1}{\zk(2)}\Res_{z=\uh}F_j(z,l).
\]
This is $\psi^{(4)}_{\beta_j}(\kappa l)$
of~\cite[(4.1)--(4.2) and Remark~4.1]{DDHL}, with no extra sign
in the odd class. By Proposition~\ref{prop:EP} and
\eqref{eq:pointwise} on the enlarged strip, shifting the line
across $\uh$ gives
\[
 \rho_j(l)=\frac{1}{2\pi i\,\zk(2)}
 \left(\int_{\Re z=\frac{3}{2}+\delta}-\int_{\Re z=\frac{1}{2}-\delta}\right)
          F_j(z,l)e^{(z-\uh)^2}\dd z.
\]
Applying~\eqref{eq:fullfe} on the left line gives two absolutely
convergent Gauss sum series by~\eqref{eq:major}. Recall that
\begin{equation}\label{eq:Ddef}
 \avw(m)=\prod_{\substack{p\mid m\\p\equiv1\ (4)}}\frac{p}{p+2},
 \qquad D_j(v)=\sum_{m\ge1}\frac{\avw(m)\rho_j(m)}{m^v}.
\end{equation}
By~\eqref{eq:pointwise} this series converges absolutely
for $\Re v>\frac{5}{4}$.

\begin{proposition}\label{prop:theta}
Assume GRH. Each $D_j(v)$ extends meromorphically to
$\Re v>\frac{1}{4}$ with polynomial growth on closed substrips away
from its poles. The only possible poles are simple, at $\frac{3}{4}$
and $\frac{1}{2}$. With $b_j=\Res_{v=\frac{1}{2}}D_j(v)$ and
$D_2=\frac{1}{4}\bigl(1+\sqrt2+\frac{1}{\sqrt2}\bigr)$, we have
\begin{equation}\label{eq:meta}
 b_0=\frac{\pi\,\ga\left(\frac{1}{4}\right)}{32\,\zk(2)}
       \frac{\zo\left(\frac{1}{2}\right)}{\zo\left(\frac{3}{2}\right)}\,D_2 E,\qquad b_1=0.
\end{equation}
\end{proposition}
\begin{proof}
We compute $b_j$ by taking two residues in opposite orders.
For $a\in\{0,1\}$ put
\[
 Z_{j,a}(z,v)=\sum_{\substack{m\ge1\\m\ {\rm odd}}}
    \frac{\avw(m)}{m^v}F_j(z,2^a m).
\]

\smallskip\noindent
\emph{Continuation of $Z_{j,a}$.}
Write $\avw(m)=\sum_{l\mid m}\gamma(l)$, where
$\gamma(l)=\mu(l)\prod_{p\mid l}\frac{2}{p+2}$ for $l\in\mathscr R$
and zero otherwise. In~\eqref{eq:inter} we take $r=1$,
$L=2^a l$, $S=2l$, $S_0=2$ and $X=\frac{M}{l}$, allowing the
remaining odd variable to share primes with $l$. Since
$\sum_{l\ll M}|\gamma(l)|\ll_\eps M^\eps$, we obtain
\begin{equation}\label{eq:Zblock}
 (z-\uh)\sum_{m\ {\rm odd}}\avw(m) F_j(z,2^a m)W_z\left(\frac{m}{M}\right)
 \ll_\eps (1+|z|)^B M^{\frac{3}{2}-\Re z+\eps}
\end{equation}
for $\frac{1}{2}\le\Re z\le\frac{3}{2}$. Integrating against $M^{-v}\frac{\dd M}{M}$
gives a normally convergent integral for $\Re v>\frac{3}{2}-\Re z$,
as the sum vanishes for small $M$. In the region of absolute
convergence the integral equals
\begin{equation}\label{eq:metacleared}
 \widehat U(v)P(z,v)(z-\uh)Z_{j,a}(z,v).
\end{equation}
The estimates on the enlarged strip in Corollary~\ref{cor:interp}
give an open overlap with $\Re z>\frac{3}{2}$ and extend the integral
to $\Re z<\frac{1}{2}$ near $v=3-2z$. Locally we may choose $U$ with
$\widehat U(v)\ne0$ and divide by this factor. The quotients
agree by cross multiplication and analytic continuation.
For the growth bound we multiply a fixed nonzero nonnegative
$U$ by $x^{-i\Im v}$. Its transform at $v$ is then bounded
away from zero on compact intervals of $\Re v$, while its
seminorms grow at most polynomially in $|\Im v|$.

\smallskip\noindent
\emph{The residue along $v=3-2z$.}
Take $\frac{1}{2}-\delta<\Re z<\frac{1}{2}$ and put $h=z-1$.
By~\eqref{eq:major}, the sum over the reflected modulus
in~\eqref{eq:fullfe} converges absolutely and uniformly in $m$. As
$\N((2^a m)_{\rm odd})=m^2$, the residue at $v+2h=1$ is the
mean of the reflected coefficients over rational $m$.
Indeed, the Dirichlet series of a periodic sequence at $1+t$,
multiplied by $t$, tends to its mean as $t\downarrow0$.
We may pass to the limit under the modulus and divisor sums
by~\eqref{eq:major} and $\sum_l\frac{|\gamma(l)|}{l}<\infty$.
The Chinese remainder theorem now separates the local means.
In particular the odd integers have density $\frac{1}{2}$, with unit
classes at $2$ independent of the odd congruences.

Averaging $g(2^a m,c)$ over all rational $m$ leaves precisely
the units $x\bmod c$ with $\Im\bigl(\frac{x}{c}\bigr)\in\Z$, since $c$ is odd.
Then $\frac{x}{c}$ is rational modulo $\OO$ and has denominator ideal
$(c)$, so $c$ is an associate of a rational integer. For
$c=n^\circ$ the surviving classes are the $\varphi(n)$ rational
units, on which the quartic symbol is one.

The same argument applies prime by prime. If $p\nmid m$,
only squarefree moduli at $p$ contribute by~\eqref{eq:pp}.
A single split prime gives mean zero by orthogonality on the
rational units, whereas $p^\circ$ contributes $p$
by~\eqref{eq:rational}. Thus in both averages all surviving
local moduli are rational, their cross factors equal one and
the two dyadic columns $1,5$ have the same average by
Lemma~\ref{lem:dyadic}.

Put $y_p=p^{2z-3}$. At an odd prime $p$ the unrestricted mean
and the contribution of the units, including their density,
are respectively
\begin{align}
 L_p^0&=\sum_{\nu\ge0}\varphi(p^\nu)p^{-2(2-z)\nu}
       =\frac{1-\frac{y_p}{p}}{1-y_p},&
 L_p^\times&=(1-p^{-1})(1+y_p).\label{eq:means}
\end{align}
Weighting by $\avw$ replaces $L_p^0$ by
$L_p^0+(\avw(p)-1)(L_p^0-L_p^\times)$. Extracting
$\prod_{p>2}L_p^0$ leaves
\begin{equation}\label{eq:Evar}
 E(z)=\prod_{p\equiv1\ (4)}
 \left(1-\frac{2}{p+2}\,
 \frac{p^{-1}(1-y_p)+(1-p^{-1})y_p^2}{1-p^{-1}y_p}\right).
\end{equation}
Each factor is $1+O(p^{-2}+p^{-1}|y_p|^2)$, giving normal
convergence for $\Re z<\frac{3}{2}$. Taking $t=p^{-\frac{1}{2}}$ in
$\frac{2-t-t^2}{1-t^3}=\frac{2+t}{1+t+t^2}$ gives $E(\uh)=E$.
Combining~\eqref{eq:fullfe}, \eqref{eq:tate} and~\eqref{eq:means},
we obtain
\begin{equation}\label{eq:polar}
 \Res_{v=3-2z} Z_{j,a}(z,v)=
 \frac{d_{j,a}(h)}{2}\,\ga(h)\zk(4h)
 \frac{\zo(3-2z)}{\zo(4-2z)}\,E(z).
\end{equation}
By~\eqref{eq:metacleared} the identity continues along the
line to a neighborhood of $z=\uh$.

\smallskip\noindent
\emph{The two residues.}
Since $(z-\uh)(v+2z-3)Z_{j,a}(z,v)$ is holomorphic near
$\bigl(\uh,\frac{1}{2}\bigr)$, we may take the residues in either order.
Taking the $z$-residue first, initially for large $\Re v$,
gives $\zk(2)D_{j,a}^{\rm o}(v)$ by~\eqref{eq:pointwise},
where
\[
 D_{j,a}^{\rm o}(v)=
  \sum_{m\ {\rm odd}}\avw(m)\rho_j(2^a m)m^{-v}.
\]
In the reverse order we use~\eqref{eq:polar} and
$\Res_{z=\uh}\zk(4z-4)=\frac{\pi}{32}$. As $-4=\lambda^4$,
$g(4l,c)=(-1)^j g(l,c)$ in parity $j$. Hence
\begin{equation}\label{eq:dyadicrecombine}
 D_j(v)=\frac{D_{j,0}^{\rm o}(v)+2^{-v}D_{j,1}^{\rm o}(v)}
                   {1-(-1)^j4^{-v}}.
\end{equation}
At $v=\frac{1}{2}$ the denominator for $j=0$ cancels the density $\frac{1}{2}$
in~\eqref{eq:polar}, so~\eqref{eq:matrix} gives~\eqref{eq:meta}.

Finally, averaging the original series in the same way,
initially for $\Re z>\frac{3}{2}$, gives
\[
 \Res_{v=1} Z_{j,a}(z,v)=
 \frac{\Ind_{j=0}}{2}\zk(4z-3)
      \frac{\zo(2z-1)}{\zo(2z)}E(2-z).
\]
This is regular at $z=\uh$, so taking the theta residue removes
the possible pole at $v=1$. By~\eqref{eq:metacleared} the only
other possible pole in $\Re v>\frac{1}{4}$ is at $v=2-\uh=\frac{3}{4}$.
\end{proof}

\subsection{Theta residues with excluded primes}
For $0\ne l\in\OO$ let
\[
 f(l)=\prod_{\substack{\pi\mid l\\\pi\nmid2}}\left(1+\frac{1}{\N\pi}\right)^{-1},
\]
with one factor per distinct primary prime.

\begin{lemma}\label{lem:omit}
For $0\ne l\in\OO$, we have
\begin{equation}\label{eq:omit}
 \Res_{u=\uh}H_j(u,l)=f(l)\rho_j(l).
\end{equation}
For odd squarefree $d>0$ and $m\in\Z$ with $(d,m)=1$ and $m\ne0$,
\begin{equation}\label{eq:rhosquare}
 \rho_j(md^2)=d^{-\frac{1}{2}}\rho_j(m).
\end{equation}
\end{lemma}
\begin{proof}
We use Suzuki's relations \cite{Suz} in the normalization
of \cite[(4.37)--(4.41)]{DDHL}. For $\pi\nmid2l_0$ and
$P=\N\pi$, they give fourth-power periodicity,
$\rho_j(l_0\pi^3)=0$, and
\begin{equation}\label{eq:suz}
 \rho_j(l_0\pi^2)=(-1)^{\epsilon(\pi)j}
 P^{-\frac{3}{4}}\overline{g(l_0,\pi)}\,
       \rho_{j+\epsilon(\pi)}(l_0).
\end{equation}
They also give $g_2(\kappa l_0,\pi)=\sqrt P$ whenever
$\rho_j(l_0\pi)\ne0$.

Apply~\eqref{eq:inverse} at $u=\uh$. For exponent one the
denominator is $1+P^{-1}$ on the support of the residue and
is nonzero elsewhere. For exponent two, \eqref{eq:suz} gives
$B\Res\mathsf F_0=P^{-1}\Res\mathsf F_2$. For exponent three
the residue vanishes. For higher exponents we use periodicity
in the numerator. Thus exclusion multiplies the residue by
$\frac{1-P^{-1}}{1-P^{-2}}=(1+P^{-1})^{-1}$ in every case.

We induct on the set of excluded primes dividing the frequency.
Changing the valuation at a new prime preserves all earlier
prime divisors, so the previous factors are common to both
terms of each difference. Removing $\zk(2)$ gives~\eqref{eq:omit}.
Finally, applying~\cite[(4.39)]{DDHL} to $d^\circ$, whose parity
is zero, and using~\eqref{eq:rational} gives~\eqref{eq:rhosquare}.
\end{proof}

\section{Continuation of the first moment}\label{sec:continuation}

We now combine the two estimates of Corollary~\ref{cor:interp}
to continue $A_j\bigl(s,\frac{1}{2}\bigr)$ to $\Re s>\frac{7}{10}$. For $M,D>0$ put
\begin{equation}\label{eq:Tblock}
 T_j(u;M,D)=(u-\uh)\zk(4u-3)
 \sum_{\substack{m,d\ge1\\(m,d)=1,\ 2\nmid d}}
    \mu(d)d\, H_j(u,md^2) W_u\left(\frac{m}{M}\right)V\left(\frac{d}{D}\right).
\end{equation}
By~\eqref{eq:inverse} and Proposition~\ref{prop:EP} this finite
sum, including the normalizing factor, is holomorphic for
$\Re u\ge1$. All denominators in~\eqref{eq:inverse} are nonzero
there.

\subsection{The local expansion}
We first apply~\eqref{eq:inverse} at the given $u$. Keeping
the local coefficients fixed, we vary $z$ in
$(z-\uh)\F_x(z,l)W_z$ and apply Corollary~\ref{cor:interp}.
We then set $z=u$. Since the local coefficients are regular
at $u=\uh$, this also gives the residue there.

Write $2^k\Vert m$. As $-4=\lambda^4$, we may replace $2^k$
in the frequency by $2^{k\bmod2}$ at the cost of the sign
$(-1)^{j\left\lfloor \frac{k}{2}\right\rfloor}$, leaving $2^k$ in the weight.
We first remove the exclusions at primes dividing $m$ exactly
once. If $p=\pi\bar\pi\Vert m$ is split, both quadratic Gauss
sums in~\eqref{eq:inverse}, divided by $\sqrt p$, equal
\begin{equation}\label{eq:sign}
 \eta_p=\left(\frac{\frac{m}{p}}{p}\right).
\end{equation}
Indeed, for $\pi=A+Bi$ the frequency after division by $\pi$
is $\bar\pi\frac{m}{p}d^2$. Since $\kappa$ is a square and the trace
character with $\frac{\bar\pi}{\pi}$ on rational residues has coefficient
$4A^2\bmod p$, the classical quadratic Gauss sum for
$p\equiv1\bmod4$ gives~\eqref{eq:sign}. At an inert prime the
normalized sum is one, as follows by applying the line
decomposition in Lemma~\ref{lem:gauss} to the quadratic
character of $\mathbb F_{p^2}^\times$.

Put $t_p=p^{\frac{3}{2}-2u}$. At a split prime the product of the two
inverse factors is
\begin{equation}\label{eq:split}
 \frac{1}{(1+t_p\eta_p)^2}
 =1+\left(\frac{1+t_p^2}{(1-t_p^2)^2}-1\right)
       -\frac{2t_p}{(1-t_p^2)^2}\eta_p.
\end{equation}
At an inert prime we write $1+((1+t_p^2)^{-1}-1)$. At higher
valuations we write $\Delta_P^{-1}=1+(\Delta_P^{-1}-1)$
and retain the terms of lower frequency in~\eqref{eq:inverse}.

In the resulting expansion let $r$ be the product of the split
primes contributing the last term in~\eqref{eq:split}. Of the remaining odd primes dividing $m$, we include in
$n$ precisely those at which we select a correction, each to
its full power in $m$.
Thus
\begin{equation}\label{eq:decomposition}
 m=2^k n r b,\qquad (r,2nd)=1,\qquad (b,2nrd)=1.
\end{equation}
Here $(n,d)=1$ and $r\in\mathscr R$. The integer $b$ need
not be squarefree, since the initial $1$ leaves the full series
unchanged at every valuation. Multiplying~\eqref{eq:sign} over
$p\mid r$ gives $\left(\frac{2^k n b}{r}\right)$ by quadratic reciprocity.
The factor $\left(\frac{b}{r}\right)$ enforces $(b,r)=1$.

\subsection{The estimate for fixed \texorpdfstring{$d$}{d}}
\begin{proposition}\label{prop:fixed}
For odd squarefree $d$, $\Re u=\frac{5}{4}$ and $M\ge1$,
\begin{equation}\label{eq:post}
 (u-\uh)\zk(4u-3)
 \sum_{(m,d)=1}H_j(u,md^2)W_u\left(\frac{m}{M}\right)
 \ll_\eps (Md)^\eps(1+|u|)^B M^{\frac{1}{4}}d^{\frac{1}{2}}.
\end{equation}
\end{proposition}
\begin{proof}
At $u=\frac{5}{4}+it_0$ the coefficient of the symbol modulo $r$ is
$a_{t_0}(r)r^{-1-2it_0}$. Fix $k,n$ and the choices above
$nd$. The remaining frequency is $Lrb$, where $L$ is obtained
from $2^{k\bmod2}nd^2$ by the selected divisions by $\pi^2$ or
$\pi^4$. Since $rb$ is a local unit, the conjugated Gauss sum
in $B$ of~\eqref{eq:localAB} contributes a character of $rb$
times a constant. Previous divisions at other primes affect
only this constant. All parity changes are fixed. A smooth
dyadic partition in $r$ allows us to apply~\eqref{eq:inter} with
\[
 X=\frac{M}{2^k n},\qquad S_0=S=2nd,
\]
and moduli bounded by a fixed power of $S$. Indeed the modulus
of $\left(\frac{2^k n}{r}\right)$ divides $8n$. Before division the norm and
length in~\eqref{eq:inter} contribute $(nd^2 X)^{\frac{1}{4}}$.

Let $\pi$ be a selected Gaussian prime of norm $P$. By
\eqref{eq:inverse} the term $\Delta_P^{-1}-1$ is $O(P^{-2})$
and leaves both $J$ and $\N(L_{\rm odd})$ unchanged.
For $e=2$, the coefficient of the term with frequency divided
by $\pi^2$ is $-\frac{B}{\Delta_P}$. Since $|g(l_0,\pi)|=\sqrt P$,
this coefficient is $O(P^{-\frac{5}{4}})$. The new character
increases $J^{\frac{1}{2}}$ by a factor of at most $P^{\frac{1}{2}}$,
while $\N(L_{\rm odd})^{\frac{1}{8}}$ decreases by a factor
of $P^{\frac{1}{4}}$. The resulting contribution is therefore
$O(P^{-1})$. For $e\ge4$, division by $\pi^4$ introduces no new
character. Its coefficient is $O(P^{-1})$ and the norm contributes
a further factor $P^{-\frac{1}{2}}$, giving $O(P^{-\frac{3}{2}})$.

When both primes above $p$ contribute characters, we may
multiply the conductor bounds. The scalar corrections at
valuation one are $O(p^{-2})$. Thus a prime of $n$ contributes
$O\bigl(\frac{1}{p}\bigr)$, and all choices at a prime of $d$ contribute
$1+O\bigl(\frac{1}{p}\bigr)$. For fixed $C,\nu>0$ we have
\begin{equation}\label{eq:exactpowers}
 \prod_{p>2}\left(1+\frac{C}{p}\sum_{e\ge1}p^{-e\nu}\right)
 <\infty.
\end{equation}
Hence summing over exact powers in $n\ll M$ costs $O_\nu(M^\nu)$.
There are only logarithmically many choices of $k$ and dyadic
intervals for $r$. This proves~\eqref{eq:post}.
\end{proof}

\subsection{A joint estimate for \texorpdfstring{$m$ and $d$}{m and d}}
\begin{proposition}\label{prop:two}
For $1\le\sigma=\Re u\le\frac{3}{2}$ and $M,D\ge1$ one has
\begin{equation}\label{eq:pre}
 T_j(u;M,D)\ll_\eps (MD)^\eps(1+|u|)^B
             M^{2-\sigma}D^{\frac{9}{2}-2\sigma}.
\end{equation}
For $\Re u=\frac{3}{2}+\delta$ the last two powers may be replaced by
$M^{\frac{1}{2}}D^{\frac{3}{2}}$, with the constant also depending on $\delta$.
\end{proposition}
\begin{proof}
In~\eqref{eq:decomposition} write $d=d_1 e$, where $d_1$ is
the product of the primes of $d$ at which we select at least
one correction. For fixed $k,n,r,d_1$ we require
\[
 (be,2nrd_1)=1,\qquad (b,e)=1.
\]
The factor $\mu(e)$ imposes squarefreeness. Put
\[
 L_0=2^{k\bmod2}nr d_1^2,\qquad
 X=\frac{M}{2^k nr},\qquad Y=\frac{D}{d_1}.
\]
The full series has argument $Lbe^2$, where the selected
divisions take $L_0$ to $L$. The symbol modulo $r$ gives a
character of $b$, and the other Gauss sums give characters of
$be^2$ of moduli dividing a fixed power of $2nrd_1$. We
apply~\eqref{eq:two} in $z$ and set $z=u$.

Before division the bound, including the factor $d_1$ but
omitting small powers and vertical factors, is
\[
 M^{\frac{1}{2}}D^{\frac{3}{2}}(MD^2)^{\frac{3}{2}-\sigma}
                    (2^k n r d_1)^{-\frac{1}{2}}.
\]
Indeed $\N((L_0)_{\rm odd})^{\frac{1}{2}}XY^2=\frac{MD^2}{2^k}$.
We may now sum absolutely over $r$. Including $p^{-\frac{1}{2}}$,
each prime of $r$ contributes $O(p^{\frac{3}{2}-2\sigma-\frac{1}{2}})=O(p^{-1})$.
The scalar corrections at valuation one are $O(p^{3-4\sigma})$.
At higher valuations we include the change in norm. The
contributions of $\Delta_P^{-1}-1$ and the terms in which
we divide the frequency by $\pi^2$ and $\pi^4$ are, respectively,
\[
 O(P^{3-4\sigma}),\qquad
 O(P^{\frac{5}{2}-3\sigma-\left(\frac{3}{2}-\sigma\right)}),\qquad
 O(P^{4-4\sigma-2\left(\frac{3}{2}-\sigma\right)}).
\]
All three are $O(P^{-1})$ for $\sigma\ge1$, and~\eqref{eq:two}
involves only small powers of the conductor. Summing over
$n,r,d_1$ by~\eqref{eq:exactpowers} gives~\eqref{eq:pre}.
On $\Re u=\frac{3}{2}+\delta$ we apply Lemma~\ref{lem:joint}
directly, omitting the norm factors.
\end{proof}

\subsection{Meromorphic continuation}
On $\Re u=\frac{5}{4}$, summing~\eqref{eq:post} absolutely over $d$
and applying~\eqref{eq:pre} give, respectively, the bounds
\[
 M^{\frac{1}{4}}D^{\frac{5}{2}},\qquad M^{\frac{3}{4}}D^2.
\]
up to $(MD)^\eps(1+|u|)^B$. Taking the powers $\frac{3}{4}$ and
$\frac{1}{4}$, respectively, we obtain
\begin{equation}\label{eq:cross}
 T_j(u;M,D)\ll_\eps (MD)^\eps(1+|u|)^B M^{\frac{3}{8}}D^{\frac{19}{8}}
                  \qquad\left(\Re u=\frac{5}{4}\right).
\end{equation}
Fix $0<\delta<\frac{1}{8}$. At $\sigma=1$, $\frac{5}{4}$ and
$\frac{3}{2}+\delta$, let $(a(\sigma),b(\sigma))$ take the
respective values
\begin{equation}\label{eq:exponents}
 \left(1,\frac{5}{2}\right),\qquad
 \left(\frac{3}{8},\frac{19}{8}\right),\qquad
 \left(\frac{1}{2},\frac{3}{2}\right).
\end{equation}
We interpolate linearly on each of the two intervening intervals.
By the local inversions and Proposition~\ref{prop:EP},
$T_j$ has finite order. Applying the three-lines theorem
to~\eqref{eq:Tblock} gives
$T_j(u;M,D)\ll_\eps (MD)^\eps(1+|u|)^B M^{a(\sigma)}D^{b(\sigma)}$.
For $\sigma=\frac{5}{4}-\delta_1$ with $0\le\delta_1\le\frac{1}{4}$, we have
\[
 a(\sigma)=\frac{3}{8}+\frac{5}{2}\delta_1,\qquad
 b(\sigma)=\frac{19}{8}+\frac{1}{2}\delta_1.
\]
Thus $a(\sigma)<\frac{1}{2}$ and $b(\sigma)<2\sigma$ hold simultaneously
on this segment precisely for $\delta_1<\frac{1}{20}$. Both inequalities
also hold for $\frac{5}{4}\le\sigma<\frac{3}{2}+\delta$, in particular at
$\sigma=\frac{3}{2}$.

\begin{proposition}\label{prop:cont}
In the tube
\begin{equation}\label{eq:region}
 \frac{6}{5}<\sigma=\Re u<\frac{3}{2}+\delta,\qquad \Re v>a(\sigma),
\end{equation}
the function
\[
 (u-\uh)P(u,v)\bigl(C_j(u,v)+\Ind_{j=0}\zeta(v)\bigr)
\]
is holomorphic and has polynomial growth on smaller tubes with
bounded real parts. In particular $A_j\bigl(s,\frac{1}{2}\bigr)$ continues
meromorphically to $\Re s>\frac{7}{10}$. Its only possible poles there
are at $1$ and $\frac{3}{4}$, of orders at most one and two, respectively.
\end{proposition}
\begin{proof}
Consider the integral
\begin{equation}\label{eq:I}
 I_j(u,v)=\int_0^\infty\int_0^\infty T_j(u;M,D)
             M^{-v}D^{-2u}\frac{\dd M}{M}\frac{\dd D}{D}
\end{equation}
The inequalities above give normal convergence in~\eqref{eq:region},
since the weights vanish for sufficiently small scales. For
$\Re u>\frac{3}{2}$ and $\Re v>1$ in this region, Fubini's theorem
and~\eqref{eq:C} give
\begin{align}
 I_j(u,v)={}&\widehat U(v)\widehat V(2u)P(u,v)(u-\uh)\zk(4u-3)
 \notag\\[-2pt]
 &\hspace{25mm}\cdot\bigl(C_j(u,v)+\Ind_{j=0}\zeta(v)\bigr).
 \label{eq:recon}
\end{align}
Both $\zk(4u-3)$ and its reciprocal are bounded in the tube.
As in~\eqref{eq:metacleared}, we choose $U,V$ with nonvanishing
transforms locally and divide by these transforms. Modulating
the weights by $x^{-i\Im v}$ and $x^{-2i\Im u}$ gives polynomial
growth.

To identify this continuation with~\eqref{eq:Cdef}, we use GRH
on $\Re v=\frac{1}{2}+\eta$ and the functional equation on
$\Re v=\frac{1}{2}-\eta$. Interpolation and a sufficiently small
choice of $\eta$ give the standard bound
\[
 L(v,\bchi)\ll_\eps (q(2+|\Im v|))^{\max\left(0,\frac{1}{2}-\Re v\right)+\eps}
\]
on fixed strips in $\Re v>0$ for the primitive characters
in~\eqref{eq:Cdef}. Thus the conductor series converges normally
for $\Re u>\frac{3}{2}$ when $\Re v\ge\frac{1}{2}$, and for
$\Re u+\Re v>2$ when $\Re v<\frac{1}{2}$. The latter condition is
$\Re s>1$. These regions meet across $\Re v=\frac{1}{2}$ for
$\Re u>\frac{3}{2}$, so~\eqref{eq:AFE} holds on the overlap.
For $u=s+\frac{1}{2}$ and $v=\frac{1}{2}$, we have
\begin{equation}\label{eq:slice}
 (u-\uh)P\left(u,\frac{1}{2}\right)=(s-1)\left(s-\frac{3}{4}\right)^2.
\end{equation}
This gives the asserted poles and growth bound.
\end{proof}

\section{The main pole and the mean of the theta coefficients}\label{sec:residues}

The lines $s=1$ and $u=\frac{5}{4}$ meet at $v=\frac{3}{4}$. We compute
the residue along each line and compare the two iterated
residues to obtain $a_j$ in Theorem~\ref{th:theta}. We take
residues at generic points, using the indicated linear forms
as transverse coordinates, and then continue in the remaining
variable.

\subsection{The residue at \texorpdfstring{$s=1$}{s=1}}

\begin{proposition}\label{prop:one}
With $C(w)$ as in \eqref{eq:mainconstant} we have
\begin{equation}\label{eq:resone}
 \Res_{s=1} A_j(s,w)=\frac{1+(-1)^j4^{-w}}{2}\, C(w)
\end{equation}
as a meromorphic identity in a neighborhood of the real segment
$\frac{1}{4}\le w\le\frac{1}{2}$.
\end{proposition}
\begin{proof}
For $\Re w>1$ we expand $L(w,\chi)$ and project onto parity
$j$, giving weights $\frac{1}{2}$ and $\frac{(-1)^j}{2}$ at $n$ and $-n$,
respectively. For $a=\pm n$ the generating series of the
characters, including the unit modulus, is
\begin{equation}\label{eq:conductor}
 \prod_{p=\pi\bar\pi\equiv1\ (4)}
 \left(1+(\vartheta_a(\pi)+\vartheta_a(\bar\pi))p^{-s}\right),
 \qquad \vartheta_a(c)=\qs{a}{c}.
\end{equation}
Removing the unit modulus does not affect the residue at $s=1$.
By reciprocity $\vartheta_a$ is a finite order Hecke character
of modulus norm bounded by a fixed power of $2n$. Dividing
\eqref{eq:conductor} by its Hecke $L$-function and omitting
factors at $2n$ as necessary gives an absolutely convergent
product for $\Re s>\frac{1}{2}$. Indeed, the linear terms agree at
split primes and inert primes have norm $p^2$. Thus GRH gives
normal convergence of $(s-1)A_j(s,w)$ for
$\Re s>\frac{1}{2}$ and $\Re w>1$.

Write $a=(-1)^e2^b n_0$ with $n_0>0$ odd and $e=0,1$.
If $4\nmid\ord_p n_0$ for some $p\mid n_0$, fix $\pi\mid p$.
By the Chinese remainder theorem choose $c\equiv1\bmod\lambda^7$
with $\qs{c}{\pi}=i$ and $c\equiv1$ at every other prime over
$n_0$. Reciprocity gives $\vartheta_a(c)=i^{\ord_p n_0}\ne1$.
If $n_0$ is a fourth power,
then $\vartheta_a(c)=\qs{2}{c}^{b+2e}$ on units since
$-4=\lambda^4$. Taking $c\equiv\beta_1\bmod\lambda^7$ coprime
to $n_0$ in the supplementary law of Lemma~\ref{lem:gauss}
shows that $\qs{2}{c}$ has order four. Thus $\vartheta_a$ is
principal precisely for $a=l^4$ or $a=-4l^4$, $l\ge1$.
In either case comparison with $\zk(s)$ gives the residue
$\mathfrak c_4\avw(l)$ in~\eqref{eq:conductor}, since
$\Res_{s=1}\zk(s)=\frac{L(1,\chi_{-4})}{2}=\frac{\pi}{8}$. As
\[
 \sum_{l\ge1}\avw(l)l^{-4w}
   =\zeta(4w)\prod_{p\equiv1\ (4)}
      \left(1-\frac{2p^{-4w}}{p+2}\right).
\]
we obtain~\eqref{eq:resone} for $\Re w>1$.

To continue the identity, consider
\[
 (s-1)(s+w-\uh)(2s+w-2)A_j(s,w).
\]
This product is holomorphic in the tube above and, by GRH,
in $\Re s>1$, $\Re w>\frac{1}{2}$. Bochner's tube theorem~\cite{Bochner}
extends it to their convex hull, which contains $s=1$ for
$\Re w>\frac{1}{2}$. Proposition~\ref{prop:cont} and~\eqref{eq:AFE}
also give a holomorphic continuation to~\eqref{eq:region}
with $0<\Re w<\frac{2}{3}$. The two continuations agree by the original
Dirichlet series for $\Re s>1$, $\Re w>\frac{1}{2}$. Along $s=1$ the
latter tube contains the segment $\frac{1}{4}\le w\le\frac{1}{2}$ and a
neighborhood of its upper endpoint, since $u=1+w$ and
$\Re v=1-\Re w>a(\Re u)$ there. Restricting the product to
$s=1$ proves the assertion.
\end{proof}

\subsection{The residue at \texorpdfstring{$u=\frac{5}{4}$}{u=5/4}}
\begin{proposition}\label{prop:bridge}
Put
\begin{equation}\label{eq:Co}
 \Co=\prod_{p\equiv1\ (4)}\left(1-\frac{1}{(p+1)^2}\right)
       \prod_{p\equiv3\ (4)}(1+p^{-2})^{-1}.
\end{equation}
Near $v=\frac{1}{2}$ and $v=\frac{3}{4}$ we have
\begin{equation}\label{eq:bridge}
 \Res_{u=\uh} C_j(u,v)=\Co D_j(v).
\end{equation}
\end{proposition}
\begin{proof}
We set $u=\uh$ in~\eqref{eq:I} for $\Re v$ large. In each
finite sum~\eqref{eq:Tblock} this amounts to taking the
individual residues.
By Lemma~\ref{lem:omit} the sum of absolute values after Mellin
integration is bounded by a constant times
\[
 \sum_{m\ge1}|\rho_j(m)|m^{-\Re v}\sum_{d\ge1}d^{-2},
\]
which converges by~\eqref{eq:pointwise}. We may therefore
interchange summation and integration. Dividing out the
Mellin factors in~\eqref{eq:recon}, we obtain
\begin{align}
 \Res_{u=\uh}C_j(u,v)
 &=\sum_{m\ge1}\frac{\rho_j(m)f(m)}{m^v}
   \sum_{(d,2m)=1}\frac{\mu(d)f(d)}{d^2}
 \notag\\
 &=\prod_{p>2}(1-p^{-2}f(p))
   \sum_{m\ge1}\frac{\rho_j(m)}{m^v}
        \prod_{\substack{p\mid m\\p>2}}
           \frac{f(p)}{1-p^{-2}f(p)}.\label{eq:mobres}
\end{align}
At split and inert primes $f(p)$ equals $\frac{p^2}{(p+1)^2}$ and
$\frac{p^2}{p^2+1}$, respectively. Thus the two products
in~\eqref{eq:mobres} are $\Co$ and $\avw(m)$.
Propositions~\ref{prop:theta} and~\ref{prop:cont} give the
required continuation.
\end{proof}

\subsection{Proof of Theorem~\texorpdfstring{\ref{th:theta}}{1.2}}\label{sec:thetapr}
We first evaluate the residue of $D_j$ at $\frac{3}{4}$. Put
\begin{equation}\label{eq:aj}
 a_j=\frac{\mathfrak c_4\left(1+\frac{(-1)^j}{\sqrt2}\right)}
              {8\Co G_j\left(\frac{1}{4}\right)}
       \prod_{p\equiv1\ (4)}
             \left(1-\frac{2}{p(p+2)}\right).
\end{equation}
By Proposition~\ref{prop:cont}, $(u-\uh)(v+u-2)C_j(u,v)$ is
holomorphic at $\bigl(\uh,\frac{3}{4}\bigr)$. Setting $u=\uh$ first gives
$\Co\Res_{v=\frac{3}{4}}D_j(v)$ at this point by~\eqref{eq:bridge}.
In the reverse order, since $s=u+v-1$ and $w=1-v$,
\eqref{eq:AFE} and~\eqref{eq:resone} give
\[
 \Res_{v=2-u}C_j(u,v)
   =\frac{1+(-1)^j4^{1-u}}{2G_j(u-1)}C(u-1).
\]
The residue of $\zeta(4w)$ at $w=\frac{1}{4}$ is $\frac{1}{4}$.
Taking the residue at $u=\uh$ now gives
$\Res_{v=\frac{3}{4}}D_j(v)=a_j$ by~\eqref{eq:mainconstant}.
We have $a_j>0$ since $G_j\bigl(\frac{1}{4}\bigr)>0$ and the product
in~\eqref{eq:aj} converges absolutely with positive factors.

By Proposition~\ref{prop:theta} the only other possible pole
in $\Re v>\frac{1}{4}$ is at $\frac{1}{2}$, with residue $b_j$.
The alternating series for $(1-2^{1-s})\zeta(s)$ is positive
at $s=\frac{1}{2}$, so $\zo\bigl(\frac{1}{2}\bigr)<0$. All other factors in $b_0$
in~\eqref{eq:meta} are positive. Hence $b_0<0$, while $b_1=0$
and $D_1$ is regular at $\frac{1}{2}$.

By Mellin inversion,
\[
 \sum_{m\ge1}\avw(m)\rho_j(m)V\left(\frac{m}{X}\right)
 =\frac{1}{2\pi i}\int_{\Re v=2}
     D_j(v)\widehat V(v)X^v\dd v.
\]
For $0<\eps<\frac{1}{4}$ we move the line to $\Re v=\frac{1}{4}+\eps$.
The residues give the two terms in~\eqref{eq:metasum}.
By Proposition~\ref{prop:theta} and the rapid decay of
$\widehat V$, the new integral is $O_{V,\eps}(X^{\frac{1}{4}+\eps})$.
This proves Theorem~\ref{th:theta}.\qed

\subsection{Squarefree rational indices}\label{sec:squarefree}
\begin{proof}[Proof of Corollary~\ref{cor:squarefree}]
Fix a nonnegative, nonzero $V\in C_c^\infty\bigl(\frac{1}{2},1\bigr)$.
Since $a_j\widehat V\bigl(\frac{3}{4}\bigr)>0$ and $0<\avw(m)\le1$,
Theorem~\ref{th:theta} gives
\[
 X^{\frac{3}{4}}\ll \sum_{m\le X}|\rho_j(m)|.
\]
Following~\cite[Lemma~8.4]{DFH}, we apply Suzuki's relations
to reduce to squarefree indices. Here the square multiplier
is rational, so~\eqref{eq:rhosquare} preserves $j$. We remove
powers of $4$ by $\rho_j(4l)=(-1)^j\rho_j(l)$ and odd fourth
powers by periodicity. If an odd prime then has exponent $3$,
so does every Gaussian prime above it, whence $\rho_j(m)=0$.
Each remaining $m$ has a unique representation
\[
 m=4^k n d^2 r^4,\qquad k\ge0,\quad n,d\ \text{squarefree},
 \quad (n,d)=1,\quad 2\nmid dr,
\]
with $n,d,r$ positive integers. Here $n$ may be even and $r$
may share primes with $nd$. By~\eqref{eq:rhosquare},
\[
 |\rho_j(m)|=d^{-\frac{1}{2}}|\rho_j(n)|.
\]
For $Y\ge1$, summing first over $d$ gives
\[
 \sum_{\substack{k\ge0,\ d,r\ge1\\4^k d^2r^4\le Y}}d^{-\frac{1}{2}}
 \ll Y^{\frac{1}{4}}\sum_{k\ge0}2^{-\frac{k}{2}}\sum_{r\le Y^{\frac{1}{4}}}\frac{1}{r}
 \ll Y^{\frac{1}{4}}\log(2Y).
\]
Let $\mathcal S_j(X)$ denote the set in Corollary~\ref{cor:squarefree}.
Since $\N(n)=n^2$, \eqref{eq:pointwise} at $z=\uh$ gives
$|\rho_j(n)|\ll_\eta n^{\frac{1}{4}+\eta}$ for any $\eta>0$. Thus
\[
 X^{\frac{3}{4}}\ll X^{\frac{1}{4}}\log(2X)
       \sum_{n\in\mathcal S_j(X)}\frac{|\rho_j(n)|}{n^{\frac{1}{4}}}
 \ll_\eta X^{\frac{1}{4}+\eta}\log(2X)\,\#\mathcal S_j(X).
\]
Taking $\eta=\frac{\eps}{2}$ proves the assertion.
\end{proof}

\subsection{The finite parts of the theta average}\label{sec:thetafp}
Write $\Fp$ for the constant Laurent coefficient and put
$f_j=\Fp_{v=\frac{1}{2}}D_j(v)$. We shall need $f_j$ to evaluate
$B_{1,j}$ in Section~\ref{sec:proof}.

\begin{corollary}\label{cor:thetafp}
Let $H$ be smooth on $[0,\infty)$, compactly supported and
equal to one near zero. Write $\widehat H(t)=\frac{1}{t}+h_0+O(t)$
at zero. Then
\begin{align}
 f_j={}&\sum_{m\ge1}\frac{\avw(m)\rho_j(m)}{\sqrt m}H\left(\frac{m}{X}\right)
            -a_j\widehat H\left(\frac{1}{4}\right)X^{\frac{1}{4}}
 \notag\\
 &\qquad-b_j(\log X+h_0)+O_{H,\eps}(X^{-\frac{1}{4}+\eps}).
 \label{eq:thetafp}
\end{align}
\end{corollary}
\begin{proof}
By Mellin inversion we may integrate $\widehat H(t)X^t D_j\bigl(\frac{1}{2}+t\bigr)$
on $\Re t=1$. We move the line to $\Re t=-\frac{1}{4}+\eps$ with
$0<\eps<\frac{1}{4}$. By Theorem~\ref{th:theta} and its proof the
residues at $\frac{1}{4}$ and $0$ are $a_j\widehat H\bigl(\frac{1}{4}\bigr)X^{\frac{1}{4}}$
and $f_j+b_j(\log X+h_0)$, respectively. Integration by parts
against $H'$ gives rapid decay on the new line.
\end{proof}

\section{The residue on the line \texorpdfstring{$2s+w=2$}{2s+w=2}}\label{sec:moving}

To determine $B_{1,j}$ we need the finite part at $u=\uh$ of
the residue along $v=3-2u$. Put $h=u-1$ and
\begin{equation}\label{eq:2factor}
 \mathfrak D(h)=
 \frac{d_{0,0}(h)+2^{2h-1}d_{0,1}(h)}{2(1-2^{4h-2})}.
\end{equation}
Thus $\mathfrak D\bigl(\frac{1}{4}\bigr)=D_2$ by Lemma~\ref{lem:dyadic}.

\begin{proposition}\label{prop:lower}
Put $\rline_j(u)=\Res_{v=3-2u}C_j(u,v)$. Near $u=\uh$ we have
\begin{align}
 \rline_0(u)&=\mathfrak D(h)\ga(h)
    \frac{\zk(4h)}{\zk(1+4h)}
    \frac{\zo(1-2h)}{\zo(2-2h)}\,\mathcal S(u),&
 \rline_1(u)&=0.\label{eq:R}
\end{align}
Here $\mathcal S(u)$ is the Euler product in~\eqref{eq:localJ}.
\end{proposition}

We first impose the conductor conditions at finitely many
primes. We then introduce a complex parameter in the local
factors to pass to all primes using the estimates of
Section~\ref{sec:right}.

\subsection{The Euler factors at odd primes}
For a fixed odd rational prime $p$ write
\[
 x=p^{-1},\qquad y=p^{2u-3},\qquad k=p^{4-4u}=\frac{x^2}{y^2},
 \qquad T=p^{3-4u}=xk.
\]
For each prime $\pi\mid p$ with $P=\N\pi$ set
\begin{equation}\label{eq:ab}
 a_P=\frac{1-P^{-1}}{1-P^{3-4u}},\qquad
 b_P=P^{u-\frac{3}{2}}\frac{1-P^{4-4u}}{1-P^{3-4u}}.
\end{equation}
For the four possible valuations of the frequency modulo four, put
\begin{align}
 A_0&=\prod_{\pi\mid p}a_P+\prod_{\pi\mid p}b_P,&
 A_2&=k\prod_{\pi\mid p}a_P+\prod_{\pi\mid p}b_P,\notag\\
 M_1&=\begin{cases}
 \displaystyle\frac{(x+y^2)(1+T)-4x^2}{(1-T)^2}&p\equiv1\ (4),\\[5pt]
 \displaystyle\frac{x+y^2}{1+T}&p\equiv3\ (4),
 \end{cases}&
 M_3&=x^3\prod_{\pi\mid p}\frac{1-P^{4u-5}}{1-P^{3-4u}}.
 \label{eq:locals}
\end{align}
The local factors are given by
\begin{align}
 J_p(u)&=(1-x)\left(1+y+
    \frac{M_1+y^2 A_2+M_3+y^4 A_0}{1-y^4}
          -\frac{x^2}{y}A_2\right),\notag\\
 S_p(u)&=\frac{1-y}{1-xy}J_p(u),\qquad
 \mathcal S(u)=\prod_{p>2}S_p(u).\label{eq:localJ}
\end{align}
If $\bigl|\Re u-\frac{5}{4}\bigr|\le\nu<\frac{1}{100}$, then
\[
 A_0\ll1,\quad A_2\ll p^{-\frac{1}{2}+2\nu},\quad
 M_1=x+y^2+O(p^{-2+4\nu}),\quad M_3\ll p^{-3+8\nu}.
\]
Consequently $S_p(u)=1+O(p^{-\frac{3}{2}+6\nu})$, so the product
converges normally. At $u=\uh$ we have $y=\sqrt x$ and
\[
 A_0=(1+y)f(p),\qquad A_2=(x+y)f(p),\qquad
 M_1=2xf(p),\qquad M_3=0.
\]
Substituting in~\eqref{eq:localJ} and using~\eqref{eq:means} gives
\[
 J_p(\uh)=(1-x^2 f(p))L_p^\times+f(p)(L_p^0-L_p^\times).
\]
Since $\frac{f(p)}{1-x^2f(p)}=\avw(p)$, we obtain
\begin{equation}\label{eq:Sloc}
 \mathcal S(\uh)=\Co E.
\end{equation}

\subsection{Reflection with finitely many exclusions}
Let $\mathcal P$ be a finite set of odd rational primes.
In~\eqref{eq:C} restrict $d$ to products of primes in $\mathcal P$
and exclude from $c$ only the primes above $p\mid md$ with
$p\in\mathcal P$. Denote the resulting right side, including
the unit modulus, by $C_{j,\mathcal P}(u,v)$.

At each excluded prime we may remove fourth powers from the
frequency without changing the exclusion. Separating valuation
zero from the positive valuations modulo four at primes of
$\mathcal P$ gives finitely many series and geometric factors.
The remaining rational variable is a unit at these primes.
After~\eqref{eq:localAB}--\eqref{eq:inverse} each local
coefficient is a function of its unit class, meromorphic in
$u$. Expanding in characters and treating $2$ as
in~\eqref{eq:dyadicrecombine}, we obtain, up to meromorphic
factors, a finite sum of series of the form
\[
 \sum_{\substack{b\ge1\\(b,S)=1}}\xi(b)b^{-v}\F_x(u,Lb),
 \qquad S=2\prod_{p\in\mathcal P}p ,
\]
where $\rad(\N L)\mid S$ and the conductor of $\xi$ divides
a fixed power of $S$. The case $r=1$ of~\eqref{eq:inter}
and the Mellin argument of~\eqref{eq:metacleared} continue
these series across $v=3-2u$ for $\frac{1}{2}-\delta<\Re u\le\frac{5}{4}$,
with a sufficiently small displacement in
Corollary~\ref{cor:interp}. The finite local denominators
give at most meromorphic singularities along the line.

We include the factor $\zk(4u-3)$ during reflection. At an
excluded prime of even exponent, the reduced exponents $0,2$
are coupled. After a change of phase the matrix taking the
excluded series to the full series and the diagonal matrix
of norm factors in the functional equation are, respectively,
\begin{equation}\label{eq:localmat}
 U_P(u)=
 \begin{pmatrix}1&P^{\frac{1}{2}-u}\\P^{\frac{5}{2}-3u}&1\end{pmatrix},
 \qquad V_P(u)=\operatorname{diag}(1,P^{2-2u}).
\end{equation}
We choose the phases simultaneously to account for both
primes above a split $p$. Let $I$ be a subset of the excluded
Gaussian primes of even exponent. Put $\pi_I=\prod_{\pi\in I}\pi$,
$\epsilon_I=\epsilon(\pi_I)$ and let $l_\varnothing$ be the
reduced frequency with all these primes removed. In component
$I$ we use the frequency $l_I=l_\varnothing\pi_I^2$ and the
dyadic class $\alpha\pi_I$ modulo squares for
$\alpha\in\mathcal B$. Define $q_\varnothing=1$ and
\begin{equation}\label{eq:phasechange}
 q_{I\cup\{\pi\}}=q_I
 (-1)^{\epsilon(\pi)(\epsilon_I+\epsilon(\pi))}
                         \frac{g(l_I,\pi)}{\sqrt P}
                         \qquad(\pi\notin I).
\end{equation}
Adjoining a different prime $\pi'$ changes the multiplier by
$(-1)^{\epsilon(\pi)\epsilon(\pi')}\left(\frac{\pi'}{\pi}\right)_{\!2}$.
By quadratic reciprocity over $\OO$ this expression is symmetric
in $\pi,\pi'$, so $q_I$ is well defined.

We multiply the full and excluded components of index
$(I,\alpha)$ by $q_I(-1)^{\epsilon_I\epsilon(\alpha)}$.
In~\eqref{eq:localAB} a factor $\pi$ of the modulus shifts
the class by $\pi$ modulo squares. With
$j=\epsilon(\alpha)+\epsilon_I+\epsilon(\pi)\bmod2$, the
ratio of the phases times $A$ equals $P^{\frac{1}{2}-u}$. The other
entry follows from $AB=P^{3-4u}$. Moreover,
\begin{equation}\label{eq:transport}
 T_{r\pi_I^2}(\alpha\pi_I,\beta\pi_I;h)
  =(-1)^{\epsilon_I(\epsilon(\alpha)+\epsilon(\beta))}
                   T_r(\alpha,\beta;h).
\end{equation}
Indeed, the character argument in~\eqref{eq:T} is unchanged.
We translate $\theta$ by $[\pi_I^2,\cdot]$ and use
$[\pi_I,-\pi_I]=1$ in the outside factor. The change of phase
cancels the sign in~\eqref{eq:transport}, so all components
have the same dyadic matrix. The extra factor $\pi^2$ in the
frequency contributes $P^{2-2u}$, proving~\eqref{eq:localmat}.
At primes of exponent one the quadratic multiplier is unchanged
by the other square factors.

For the excluded pair we thus obtain
\begin{equation}\label{eq:localconj}
 U_P(u)^{-1}V_P(u)U_P(2-u)
   =\begin{pmatrix}a_P&b_P\\ b_P&P^{2-2u}a_P\end{pmatrix}
\end{equation}
with $a_P,b_P$ as in~\eqref{eq:ab}. The matrices at distinct
primes act on separate indices. For exponents one and three,
\eqref{eq:inverse} gives the respective scalar factors
\begin{equation}\label{eq:oddscalars}
 P^{1-u}\frac{1+P^{2u-\frac{5}{2}}\eta_\pi}
                    {1+P^{\frac{3}{2}-2u}\eta_\pi},
 \qquad
 P^{3-3u}\frac{1-P^{4u-5}}{1-P^{3-4u}},
\end{equation}
where $\eta_\pi=\frac{g_2(\kappa l_0,\pi)}{\sqrt P}$ and $l_0$ is
the frequency with its single factor $\pi$ removed.

\subsection{Averaging the reflected terms}
Take $\frac{1}{2}-\delta<\Re u<\frac{1}{2}$. After removing the prescribed
prime powers from $m$, we average over the remaining rational
variable, a unit at $\mathcal P$. By~\eqref{eq:major} the
reflected modulus sums converge absolutely. At an unrestricted
prime the fixed factor in the frequency is a local unit.
Changing variables by this unit in the Gauss sum introduces
only a constant of modulus one. Thus, as in~\eqref{eq:means},
the reflected modulus must be rational there. At an excluded
prime the local modulus is one, so the reflected Gauss sum is
independent of the free unit at that prime.

Call a subset of the primes of even exponent rational if it
contains both primes or neither prime above each split $p$.
The input subset $I$ is rational. For any such subset $q_I=1$.
Indeed, adjoin whole rational primes in~\eqref{eq:phasechange}.
At an inert prime the multiplier is one by~\eqref{eq:rational}.
At a split prime the two multipliers have product
$\frac{g(l_I,p^\circ)}{p}=1$ by~\eqref{eq:crt} and~\eqref{eq:rational},
where $I$ is the preceding rational subset.

If an output subset $J$ contains just one prime above a split
$p$, then $q_J$ contains a nontrivial quartic character of the
free unit at $p$. All other local phases are independent of
that unit, since~\eqref{eq:oddscalars} involves other primes.
Averaging therefore leaves only rational output subsets.
For these the fixed frequency factor at every unrestricted
prime is rational and its quartic symbol against a rational
modulus is one. All phases are then one. The dyadic indices
can shift only by the class of $5$, preserving the input parity
pair. The two output columns have equal means by
Lemma~\ref{lem:dyadic}.

For reduced exponent zero the two surviving entries in the
product of~\eqref{eq:localconj} sum to $A_0$. For exponent two
they sum to $A_2$, since $\prod_{\pi\mid p}P^{2-2u}=k$.
For exponent one at a split prime the two signs agree
by~\eqref{eq:sign} and are equally often positive and negative.
Including $p^{-v}=y$ on the line of the residue, we obtain
\[
 \frac{x}{2}\sum_{\pm}
       \left(\frac{1\pm p^{2u-\frac{5}{2}}}{1\pm p^{\frac{3}{2}-2u}}\right)^2
 =\frac{(x+y^2)(1+T)-4x^2}{(1-T)^2}.
\]
At an inert prime the sign is one, giving $\frac{x+y^2}{1+T}$.
Multiplying the second factor in~\eqref{eq:oddscalars} over
$\pi\mid p$ and then by $y^3$ gives $M_3$. This
proves~\eqref{eq:locals}.

At $p\in\mathcal P$ the free unit has density $1-x$.
If $p\nmid md$, the unrestricted local modulus contributes
$1+y$ conditional on that unit. If $p\mid m$, removing fourth
powers at the excluded primes gives a geometric series of ratio
$y^4$ for each positive valuation class. If $p\mid d$, then
$p\nmid m$, the frequency has exponent two and the M\"obius
weight is $-p^{1-2u}=-\frac{x^2}{y}$. These three contributions give
$J_p(u)$. At the remaining odd primes the factor is
$L_p^0=\frac{1-xy}{1-y}$.

Finally, by~\eqref{eq:dyadicrecombine} at $v=1-2h$, summing
over the powers of $2$ in $m$ and including the odd density
gives $\mathfrak D(h)$ for $j=0$ and zero for $j=1$.
Using~\eqref{eq:tate} and removing $\zk(1+4h)$, we obtain
\begin{equation}\label{eq:finiteR}
 \Res_{v=3-2u} C_{j,\mathcal P}(u,v)=
 \Ind_{j=0}\mathfrak D(h)\ga(h)
       \frac{\zk(4h)}{\zk(1+4h)}
       \frac{\zo(1-2h)}{\zo(2-2h)}
       \prod_{p\in\mathcal P}S_p(u).
\end{equation}
By continuation this identity holds near $u=\uh$.

\subsection{Passage to the full conductor restriction}
To complete the proof of Proposition~\ref{prop:lower}, we
introduce $\alpha\in\C$. At each odd $p\mid m$ we keep the
unrestricted term and multiply the difference between the
excluded and unrestricted sums by $p^{-\alpha}$. In the
expansion of Section~\ref{sec:continuation} this weights every
choice other than the initial $1$ by $p^{-\alpha}$, once per
rational prime. At $p\mid d$ we keep all exclusions and multiply
the outside weight by $p^{-\alpha}$. By~\eqref{eq:decomposition}
the total multiplier is
\begin{equation}\label{eq:damp}
       \rad(n)^{-\alpha}r^{-\alpha}d^{-\alpha}.
\end{equation}
For fixed $m,d$ only finitely many primes occur, and $\alpha=0$
gives~\eqref{eq:C}. Restricting to a finite set $\mathcal P$
gives
\[
 \sum_{\mathcal Q\subset\mathcal P}
 \left(\prod_{p\in\mathcal Q}p^{-\alpha}\right)
 \left(\prod_{p\in\mathcal P\setminus\mathcal Q}(1-p^{-\alpha})\right)
 C_{j,\mathcal Q}(u,v).
\]
Indeed, every prime of $d$ must belong to $\mathcal Q$, while
a prime of $m$ contributes a linear combination of the two
exclusion conditions. These commute on the original modulus
sum. Thus the product in~\eqref{eq:finiteR} becomes
\begin{equation}\label{eq:deformedproduct}
 \prod_{p\in\mathcal P}\bigl(1+p^{-\alpha}(S_p(u)-1)\bigr).
\end{equation}

\smallskip\noindent
\emph{Uniformity in $\alpha$.}
For the full series with weight~\eqref{eq:damp},
Propositions~\ref{prop:fixed} and~\ref{prop:two} hold locally
uniformly for $\Re\alpha\ge0$. In the first proof we absorb
$r^{-\alpha}$ into the cutoff on $r\asymp R$. In the second
we write $d=d_1e$ and absorb $e^{-\alpha}$ into the weight
on $e$. After extracting the powers of the lengths, all
derivatives are bounded on compact parameter sets.
For $\Re\alpha>-\delta'$ the additional cost is at most
$O((MD)^{\delta'})$ since $\rad(n)rd\ll MD$. The saving
in~\eqref{eq:cross} allows us to choose $\delta'>0$ so that
\eqref{eq:I} converges normally in a fixed neighborhood of
$\bigl(\uh,\frac{1}{2}\bigr)$ for $\Re\alpha>-\delta'$. Multiplication by
$(u-\uh)(v+2u-3)$ therefore gives a holomorphic function of
$u,v,\alpha$ there.

\smallskip\noindent
\emph{Passage to the limit.}
For $\Re\alpha>3$ the finite sums converge to the full series
after this regularization. Indeed we may sum absolutely over
the choices of primes. For fixed $k,n,r,d$ we apply the $r=1$
case of~\eqref{eq:inter} in $b$, absorbing the fixed $r$ into
$L$ and taking $X=\frac{M}{2^k n r}$. Before division the norm and
length contribute at most $(Md^2)^{\frac{3}{2}-\Re u}$ and the quadratic
twist costs at most $r^{\frac{1}{2}}$. For $\bigl|\Re u-\frac{5}{4}\bigr|\le\nu<\frac{1}{100}$,
we include the conductor and norm factors as in the proof of
Proposition~\ref{prop:fixed}. For $\Delta_P^{-1}-1$ and the
terms in which we divide the frequency by $\pi^2$ and $\pi^4$
we obtain, respectively,
\[
 O(P^{-2+4\nu}),\qquad O(P^{-1+2\nu}),\qquad
 O(P^{-\frac{3}{2}+2\nu}).
\]
Each prime of $r$ costs $O(p^{-\frac{1}{2}+2\nu})$ before the factor
$r^{-\alpha}$. With $\rad(n)^{-\alpha}r^{-\alpha}$ the sum
over these choices is $O_\eps(M^\eps)$ by~\eqref{eq:exactpowers}.
The choices at primes of $d$ contribute $O_\eps(d^\eps)$.
Integrating over $D$ gives, up to bounded factors on compact
subsets, the majorant
\[
 M^{\frac{3}{2}-\Re u+\eps}
       \sum_{d\ge1}d^{4-4\Re u-\Re\alpha+\eps}.
\]
Near $\bigl(\uh,\frac{1}{2}\bigr)$ this is summable over $d$ and integrable
against $M^{-\Re v}\frac{\dd M}{M}$ at infinity. Since the finite
restrictions agree termwise for sufficiently large $\mathcal P$,
dominated convergence gives normal convergence.

Restricting the holomorphic product to $v=3-2u$ gives $u-\uh$
times the desired residue. By the bound following~\eqref{eq:localJ},
the products in~\eqref{eq:deformedproduct} converge normally
near $u=\uh$ for $\Re\alpha>-\delta'$ after decreasing $\delta'$
if necessary. Thus the identity for $\Re\alpha>3$ continues
to $\alpha=0$. The unit term is regular here. This
proves~\eqref{eq:R} and completes the proof of
Proposition~\ref{prop:lower}.

\section{Proof of Theorem~\texorpdfstring{\ref{th:main}}{1.1}}\label{sec:proof}

\noindent\textit{The Laurent expansion at $s=\frac{3}{4}$.}
The residues in Propositions~\ref{prop:bridge} and~\ref{prop:lower}
determine the principal part of $A_j\bigl(s,\frac{1}{2}\bigr)$ at $s=\frac{3}{4}$.
With $f_j$ as in Section~\ref{sec:thetafp}, put
\begin{equation}\label{eq:B1}
 B_{1,0}=\Co f_0+\frac{1}{2}\Fp_{u=\uh}\rline_0(u),\qquad
 B_{1,1}=\Co f_1,\qquad B_1=B_{1,0}+B_{1,1}.
\end{equation}
Near the intersection of the lines in~\eqref{eq:twolines}, write
\[
 U=u-\uh,\qquad V=v+2u-3,\qquad
 \mathcal H_j(U,V)=UV C_j(u,v).
\]
By Proposition~\ref{prop:cont}, $\mathcal H_j$ is holomorphic
near the origin. Its restrictions to the axes are
\begin{align*}
 \mathcal H_j(0,V)&=V\Co D_j\left(\frac{1}{2}+V\right),\\
 \mathcal H_j(U,0)&=U\rline_j(\uh+U).
\end{align*}
Thus $\mathcal H_j(0,0)=\Co b_j=\Res_{u=\uh}\rline_j(u)$,
in agreement with~\eqref{eq:Sloc}. The derivatives with respect
to $V$ and $U$ at the origin are $\Co f_j$ and
$\Fp_{u=\uh}\rline_j(u)$, respectively.
At $w=\frac{1}{2}$ we have $G_j\bigl(\frac{1}{2}\bigr)=1$, $U=s-\frac{3}{4}$ and $V=2U$.
Taylor expansion gives
\begin{equation}\label{eq:laurent}
 A_j\left(s,\frac{1}{2}\right)=\frac{\mathcal H_j(U,2U)}{2U^2}
 =\frac{\Co b_j}{2\left(s-\frac{3}{4}\right)^2}
        +\frac{B_{1,j}}{s-\frac{3}{4}}+O(1).
\end{equation}
To identify the leading coefficient, we use
\begin{equation}\label{eq:simplify}
 \frac{\pi\Co}{8\zk(2)}=\mathfrak c_4,\qquad
 D_2\frac{1-2^{-\frac{1}{2}}}{1-2^{-\frac{3}{2}}}=\frac{1}{2\sqrt2}.
\end{equation}
Indeed, after removing $\frac{\pi}{8}$ from the first identity the
split and inert factors on the left are $\bigl(1+\frac{2}{p}\bigr)\bigl(1-\frac{1}{p}\bigr)^2$
and $1-p^{-2}$, respectively. The second follows from the
value of $D_2$ in Proposition~\ref{prop:theta}. Substitution
in~\eqref{eq:meta} gives $\frac{\Co b_0}{2}=B_2$ as in~\eqref{eq:B}.
Since $b_0<0$ and $b_1=0$, only the even characters give a
double pole. Pairing $\chi$ with $\bchi$ shows that the
Laurent coefficients are real.

\smallskip\noindent
\textit{Evaluation of $B_1$.}
To evaluate the finite part in~\eqref{eq:B1}, put
\[
 \mathcal L(h)=\frac{\mathfrak D(h)\ga(h)}{\zk(1+4h)}
       \frac{\zo(1-2h)}{\zo(2-2h)}\mathcal S(1+h).
\]
Since $\zk(s)=(1-2^{-s})\zeta(s)L(s,\chi_{-4})$ and
$\rline_0(u)=\zk(4h)\mathcal L(h)$, we have
\begin{equation}\label{eq:FPR}
 \frac{1}{2}\Fp_{u=\uh}\rline_0(u)
 =B_2\left\{4\left(\gamma+\log 2+
    \frac{L'}{L}(1,\chi_{-4})\right)
       +\frac{\mathcal L'}{\mathcal L}\left(\frac{1}{4}\right)\right\},
\end{equation}
where $\gamma$ is Euler's constant. By~\eqref{eq:Sloc}
and~\eqref{eq:simplify}, $B_2=\frac{\pi}{64}\mathcal L\bigl(\frac{1}{4}\bigr)$.
Normal convergence permits termwise differentiation
in~\eqref{eq:localJ}. Thus~\eqref{eq:thetafp} and~\eqref{eq:FPR}
determine $B_1$ independently of the original moment.

Alternatively, choose $U,V$ in~\eqref{eq:I} with
$\widehat U\bigl(\frac{1}{2}\bigr)\widehat V\bigl(\frac{5}{2}\bigr)\ne0$. The function
\begin{equation}\label{eq:derivative}
 K_j(u)=\frac{I_j\left(u,\frac{1}{2}\right)}
 {\left(u-\frac{3}{2}\right)\widehat U\left(\frac{1}{2}\right)\widehat V(2u)\zk(4u-3)}
\end{equation}
is holomorphic near $\uh$. By~\eqref{eq:recon} and~\eqref{eq:slice},
\[
 K_j(u)=(u-\uh)^2
 \left(A_j\left(u-\frac{1}{2},\frac{1}{2}\right)+\Ind_{j=0}\zeta\left(\frac{1}{2}\right)\right).
\]
Comparing with~\eqref{eq:laurent} gives $K_j(\uh)=\frac{\Co b_j}{2}$
and $K_j'(\uh)=B_{1,j}$. Normal convergence allows us to
differentiate under the integral in~\eqref{eq:derivative}.

\smallskip\noindent
\textit{Mellin inversion.}
For $\sigma>1$ we have
\[
 \mm_j(Q;\Phi)=\frac{1}{2\pi i}\int_{\Re s=\sigma}
                A_j\left(s,\frac{1}{2}\right)\widehat\Phi(s)Q^s\dd s.
\]
We move the line to $\Re s=\frac{7}{10}+\eps$ with $0<\eps<\frac{1}{20}$.
By Proposition~\ref{prop:cont} and the rapid decay of
$\widehat\Phi$, the new integral is
$O_{\Phi,\eps}(Q^{\frac{7}{10}+\eps})$. By~\eqref{eq:resone} the
residue at $s=1$ is $\frac{2+(-1)^j}{4}C_4\widehat\Phi(1)Q$,
where $C_4>0$ by~\eqref{eq:mainconstant}. At $s=\frac{3}{4}$,
\eqref{eq:laurent} gives the residue
\[
 Q^{\frac{3}{4}}\left\{\Ind_{j=0}B_2
 \left(\widehat\Phi\left(\frac{3}{4}\right)\log Q+\widehat\Phi'\left(\frac{3}{4}\right)\right)
             +B_{1,j}\widehat\Phi\left(\frac{3}{4}\right)\right\}.
\]
This proves~\eqref{eq:splitmain}. Summing over $j$ gives~\eqref{eq:main}.\qed


\begin{thebibliography}{99}
\bibitem{Bochner}
S. Bochner, \href{https://doi.org/10.2307/1968709}{A theorem on analytic continuation of functions in several variables},
\emph{Ann.\ of Math.} (2) \textbf{39} (1938), 14--19.
\bibitem{CDF}
C. Castillo, A. de Faveri and A. Dunn,
\emph{Non-vanishing for quartic Hecke $L$-functions and ranks of elliptic curves},
\href{https://arxiv.org/abs/2604.01316v2}{arXiv:2604.01316v2}.
\bibitem{Cech}
M. \v{C}ech, \emph{First moment of quadratic Dirichlet $L$-functions with secondary terms},
\href{https://arxiv.org/abs/2509.03197}{arXiv:2509.03197}.
\bibitem{DDHL}
C. David, A. Dunn, A. Hamieh and H. Lin,
\emph{Quartic Gauss sums over primes and metaplectic theta functions},
\href{https://arxiv.org/abs/2306.11875v5}{arXiv:2306.11875v5}.
\bibitem{deFaveri}
A. de Faveri, \emph{Optimal large sieve for fixed order characters},
\href{https://arxiv.org/abs/2610.04045v1}{arXiv:2610.04045v1}.
\bibitem{DFH}
A. de Faveri, A. Dunn and J. Hoffstein,
\emph{Non-orthogonality of the cubic and quartic large sieves via Rankin--Selberg},
\href{https://arxiv.org/abs/2607.07911v2}{arXiv:2607.07911v2}.
\bibitem{DIPP}
A. Diaconu, B. Ion, V. Pa\c{s}ol and A. A. Popa,
\emph{On the second moment and non-vanishing of central values of
Hecke $L$-functions of $r$-th order characters},
\href{https://arxiv.org/abs/2607.27131v1}{arXiv:2607.27131v1}.
\bibitem{EP}
C. Eckhardt and S. J. Patterson,
\href{https://doi.org/10.1112/plms/s3-64.2.225}{On the Fourier coefficients of biquadratic theta series},
\emph{Proc. London Math. Soc.} (3) \textbf{64} (1992), 225--264.
\bibitem{GZ1}
P. Gao and L. Zhao,
\href{https://doi.org/10.1016/j.jnt.2021.04.021}{Moments of central values of quartic Dirichlet $L$-functions},
\emph{J. Number Theory} \textbf{228} (2021), 342--358.
\bibitem{GZ}
P. Gao and L. Zhao,
\href{https://doi.org/10.1016/j.jnt.2024.02.007}{First moment of central values of some primitive Dirichlet $L$-functions with fixed order characters},
\emph{J. Number Theory} \textbf{261} (2024), 125--142.
\bibitem{Hamdar}
M. H. Hamdar,
\href{https://doi.org/10.1007/s00208-026-03341-8}{Hecke $L$-functions away from the central line},
\emph{Math. Ann.} \textbf{394} (2026), Paper No.~74,
\href{https://arxiv.org/abs/2509.06152v2}{arXiv:2509.06152v2}.
\bibitem{HongCubic}
Z. Hong, \emph{A secondary term in the first moment of primitive cubic Dirichlet $L$-functions},
\href{https://arxiv.org/abs/2611.01451v2}{arXiv:2611.01451v2}.
\bibitem{Hong}
Z. Hong, \emph{Improved first moments of primitive quartic and sextic Dirichlet $L$-functions},
\href{https://arxiv.org/abs/2611.01452}{arXiv:2611.01452}.
\bibitem{FF}
Z. Hong, \emph{The first moment of primitive quartic $L$-functions with a secondary term},
\href{https://arxiv.org/abs/2506.14656v2}{arXiv:2506.14656v2}.
\bibitem{IK}
H. Iwaniec and E. Kowalski, \emph{Analytic Number Theory},
Amer. Math. Soc. Colloq. Publ., vol.~53, American Mathematical Society,
Providence, RI, 2004.
\bibitem{Suz}
T. Suzuki, Some results on the coefficients of the biquadratic theta series,
\emph{J. Reine Angew. Math.} \textbf{340} (1983), 70--117.
\end{thebibliography}
\end{document}